\documentclass[11pt,reqno]{amsart}
\usepackage[utf8]{inputenc}
\usepackage{amsmath,amssymb}
\usepackage{hyperref}
\usepackage{mathtools}
\usepackage{cite}
\usepackage{tikz}
\usetikzlibrary{automata}
\usepackage{enumitem}
\usepackage{mathrsfs}

\theoremstyle{plain}
\newtheorem{thm}{Theorem}[section]

\newtheorem{cor}[thm]{Corollary}
\newtheorem{lem}[thm]{Lemma}
\newtheorem{prop}[thm]{Proposition}

\theoremstyle{remark}
\newtheorem{rmk}[thm]{Remark}
\newtheorem{problem}[thm]{Open Problem}

\theoremstyle{definition}
\newtheorem{example}[thm]{Example}

\newcommand{\malcev}{\mathbin{\hbox{$\bigcirc$\rlap{\kern-8.25pt\raise0,50pt\hbox{${\tt
  m}$}}}}}
\newcommand{\smalcev}{\mathbin{\hbox{$\bigcirc$\rlap{\kern-7pt\raise0,30pt\hbox{${\tt
  m}$}}}}}

\newcommand{\HH}{\mathrel{\mathscr H}}

\newcommand{\soc}{\mathop{\mathrm{soc}}\nolimits}
\newcommand{\rad}{\mathop{\mathrm{rad}}\nolimits}

\newcommand{\kk}{\mathbb K}

\def\pv#1{\ensuremath{\mathsf{#1}}}
\usepackage{listings}
\lstdefinelanguage{GAP}{%
  morekeywords={%
    Assert,Info,IsBound,QUIT,%
    TryNextMethod,Unbind,and,break,%
    continue,do,elif,%
    else,end,false,fi,for,%
    function,if,in,local,%
    mod,not,od,or,%
    quit,rec,repeat,return,%
    then,true,until,while%
  },%
  sensitive,%
  morecomment=[l]\#,%
  morestring=[b]",%
  morestring=[b]',%
}[keywords,comments,strings]
\lstdefinestyle{sharpc}{language=[Sharp]C, frame=lr, rulecolor=\color{blue!80!black}}
\usepackage[T1]{fontenc}
\usepackage{xcolor}
\usepackage{bookmark}
\begin{document}
\title[Determinants of Semigroups with Central Idempotents]
{The Determinant of a Class of Finite Semigroups
with Central Idempotents}
\author{M.H. Shahzamanian}
\address{M.H. Shahzamanian\\ Centro de Matem\'atica e Departamento de Matem\'atica, Faculdade de Ci\^{e}ncias,
Universidade do Porto, Rua do Campo Alegre, 687, 4169-007 Porto, Portugal}
\email{m.h.shahzamanian@gmail.com}

\begin{abstract}
Steinberg developed a method for computing the
determinants of finite commutative semigroups,
based on a decomposition of the semigroup
algebra into contracted monoid algebras.
In this paper, we extend Steinberg's method
for computing the determinants of the individual
components to a class of noncommutative finite
semigroups with central idempotents.

Under three structural conditions on the monoids
arising from the decomposition, we construct
a character basis that enables us to realize
each contracted monoid algebra as a twisted
contracted semigroup algebra.
By investigating the structure of the socle
and computing the determinant of the
change-of-basis matrix, we obtain an explicit
factorization of the semigroup determinant
into powers of linear polynomials whenever
the determinant is not identically zero.

We also investigate whether these three
conditions are necessary for the corresponding
contracted monoid algebras to be Frobenius.
We show that the first two conditions are
not necessary, while the necessity of the
third remains an open question, for which
we obtain partial answers.
\end{abstract}

\maketitle

\section{Introduction}

The concept of the group determinant for finite
groups was introduced by Dedekind in the 1880s
and subsequently studied extensively by Frobenius.
Smith considered the determinant of a
$G\times G$ matrix whose entry at position
$(g,h)$ is $x_{gh}$, where $G$ is a finite
group and $x_k$ is an indeterminate for each
$k\in G$ \cite{Smith}.
This concept was later extended to finite
semigroups and investigated by various authors
\cite{Lindstr, Wilf, Wood}.

One motivation for studying semigroup determinants
arises from coding theory, particularly from
the extension of the MacWilliams theorem
from codes over finite fields to codes over
finite rings. In this context, finite Frobenius
rings play an important role, and the nonvanishing
of certain semigroup determinants is closely
related to the Frobenius property
\cite{Wood-Duality}.

The determinant of a finite semigroup $S$
is nonzero if and only if $\mathbb{C}S$
is a Frobenius algebra
(see \cite[Theorem 2.1]{Ste-Fac-det}
and \cite[Chapter 16, Proposition 18]{Okn}).


The approach to computing semigroup determinants
introduced in \cite{Ste-Fac-det} and subsequently
developed in \cite{Sha-Det, Sha-Det2, Sha-Det3, Sha-Det4}
can be viewed as consisting of two main stages.

The first stage concerns the decomposition of the
semigroup algebra into simpler algebraic structures.
The key ingredient in this stage is to equip the
semigroup $S$ with a partially ordered set structure
and to define a mapping $Z$ that sends each element
of $S$ to the sum of all elements less than or equal
to it with respect to this partial order.
When $Z$ induces an isomorphism of
$\mathbb{C}$-algebras, the computation of the
semigroup determinant can be reduced to that of
the determinant associated with its image under $Z$.

In \cite{Ste-Fac-det}, Steinberg established such
a decomposition for finite semigroups with central
idempotents. This approach was subsequently
extended in \cite{Sha-Det} to finite semigroups
with commuting idempotents, that is, semigroups
in the pseudovariety $\pv{ECom}$.

In \cite{Sha-Det2}, the study was extended beyond
$\pv{ECom}$ to certain finite semigroups containing
pairs of noncommuting idempotents, with particular
attention to $\ll$-smooth semigroups.
The developed approach was applied in
\cite{Sha-Det3} to compute the determinants
of Layered Catalan monoids.
A further extension of this approach beyond
the class of $\ll$-transitive semigroups was
investigated in \cite{Sha-Det4}, where the
determinants of $\lll$-smooth semigroups
were studied.

The second stage concerns the computation of
the determinants associated with the individual
components arising from the decomposition.
For finite semigroups with central idempotents,
these components are contracted monoid algebras
of finite monoids with zero whose nonunit
elements are nilpotent.
In \cite{Ste-Fac-det}, Steinberg developed a
method for computing the determinants of these
components in the commutative case.

While our previous work was primarily concerned
with extending the first stage to broader classes
of finite semigroups, the present paper focuses
on the second stage. Our aim is to extend
Steinberg's method for computing the determinants
of the individual components to a class of
noncommutative finite semigroups with central
idempotents.

For this purpose, we impose three structural
conditions on the monoids arising from the
decomposition. These conditions concern the
commutativity of their groups of units, the
well-definedness of multiplication on the
corresponding quotient monoids, and the ideal
property of certain subsets associated with
the characters of their groups of units.

Under the above conditions, we construct a basis
of each contracted monoid algebra using the
irreducible characters of its group of units.
Unlike in the commutative case, the corresponding
character idempotents need not be central.
Nevertheless, we show that the contracted monoid
algebra is isomorphic to a twisted contracted
semigroup algebra with respect to the new basis.

By investigating the structure of the socle,
we obtain a factorization of the corresponding
contracted twisted determinant into powers of
linear polynomials. We explicitly determine
these linear factors, their exponents, and the
multiplicative constant. Furthermore, by computing
the determinant of the change-of-basis matrix,
we obtain an explicit formula for the contracted
monoid determinant in the original variables.
Combining these results with Steinberg's
decomposition of semigroup algebras of finite
semigroups with central idempotents, we obtain
an explicit formula for the semigroup determinant
of the class of semigroups under consideration.

We also investigate whether these three
conditions are necessary for the corresponding
contracted monoid algebras to be Frobenius.

Concerning the first condition, the
classical factorization of the group
determinant already provides examples
of Frobenius algebras arising from
nonabelian groups. Further examples can
be obtained by successively adjoining
zero elements to such groups.
However, we present an example of a
finite monoid with a nonabelian group
of units whose contracted monoid algebra
is Frobenius and which cannot be obtained
merely by successively adjoining zero
elements to a group.

Concerning the second condition, we
construct a finite monoid with an abelian
group of units whose contracted monoid
algebra is Frobenius, although multiplication
on the corresponding quotient monoid is
not well-defined.

Whether the third condition is necessary
for the Frobenius property remains an
open question. We establish a sufficient
condition on Green's $\mathcal{D}$-classes
contained in the nilpotent ideals of
these monoids that ensures the third
condition holds.
Furthermore, we establish several
structural results concerning contracted
monoid algebras and investigate the
relationship between the Frobenius property
and the ideal property of the subsets
associated with the characters of the
groups of units.
In particular, we obtain partial answers
to the open question when the group
of units is cyclic of order $2$ or $4$.

The paper is organized as follows.
In Section~\ref{Prelim}, we recall the basic
definitions and results concerning semigroups,
Frobenius algebras, and semigroup determinants,
as well as Steinberg's decomposition of
semigroup algebras of finite semigroups
with central idempotents.
In Section~\ref{OrbitFrobenius}, we introduce
our three structural conditions and investigate
their relationship with the Frobenius property
of the corresponding contracted monoid algebras.
In Section~\ref{CentralIdempotentDeterminant},
we construct the character basis and establish
our general determinant factorization formula.
We conclude this section by illustrating the
developed approach through explicit computations
of the determinants of two noncommutative finite
monoids satisfying our three structural conditions
and having different orbit structures and
nilpotency indices.


\section{Preliminaries}\label{Prelim}
\subsection{Semigroups}

For standard notation and terminology regarding semigroups, we refer the reader to~\cite[Chap.~5]{Alm}, \cite[Chaps.~1--3]{Cli-Pre}, and~\cite[Appendix~A]{Rho-Ste}.

Let \( S \) be a finite semigroup, and let \( a, b \in S \). Green’s relations, originally introduced by Green~\cite{Gre}, are defined as follows:
\begin{itemize}
    \item \( a \mathrel{\mathcal{R}} b \) if and only if \( aS^1 = bS^1 \),
    \item \( a \mathrel{\mathcal{L}} b \) if and only if \( S^1a = S^1b \),
    \item \( a \mathrel{\mathcal{H}} b \) if and only if \( a \mathrel{\mathcal{R}} b \) and \( a \mathrel{\mathcal{L}} b \),
    \item \( a \mathrel{\mathcal{J}} b \) if and only if \( S^1aS^1 = S^1bS^1 \).
\end{itemize}
If \( S \) contains an identity element, then we set \( S^1 = S \). Otherwise, we define \( S^1 = S \cup \{1\} \), where \( 1 \) acts as an identity. 
The \( \mathcal{R}, \mathcal{L}, \mathcal{H}, \mathcal{J} \)-classes of an element \( a \in S \) are denoted by \( R_a, L_a, H_a \), and \( J_a \), respectively.

The relation $\mathcal{D}$ is defined as
the join of $\mathcal{R}$ and $\mathcal{L}$
in the lattice of equivalence relations on $S$.
Since $S$ is finite, we have
$\mathcal{D}=\mathcal{J}$.
We denote the $\mathcal{D}$-class of
an element $a\in S$ by $D_a$.
Each $\mathcal{D}$-class can be represented
by an egg-box diagram, in which the rows
correspond to the $\mathcal{R}$-classes,
the columns correspond to the
$\mathcal{L}$-classes, and their intersections
correspond to the $\mathcal{H}$-classes.
The lines connecting the egg-boxes represent
the covering relations in the partial order
on the $\mathcal{D}$-classes, defined by
\[
D_a\leq D_b
\quad\text{if and only if}\quad
S^1aS^1\subseteq S^1bS^1.
\]

We also consider a generalization of the
$\mathcal{L}$-relation, introduced by
Fountain et al.~\cite{Fou-Gom-Gou}.
We write $a\mathrel{\widetilde{\mathcal{L}}}b$
if and only if $a$ and $b$ share the same
set of idempotent right identities, that is,
\[
ae=a \quad\text{if and only if}\quad be=b
\]
for every $e\in E(S)$.
The dual relation \( \widetilde{\mathcal{R}} \) is defined analogously, and we set \( \widetilde{\mathcal{H}} = \widetilde{\mathcal{L}} \cap \widetilde{\mathcal{R}} \). The corresponding equivalence classes of an element \( s \in S \) are denoted by \( \widetilde{L}_s, \widetilde{R}_s \), and \( \widetilde{H}_s \), respectively. For additional background, see~\cite{Lawson-Sem-Cat}.

An element \( e \in S \) is called \emph{idempotent} if \( e^2 = e \). The set of all idempotents in \( S \) is denoted by \( E(S) \). 


Let $M$ be a finite monoid with zero $z$
and group of units $G$ such that
$N=M\setminus G$ is a nilpotent ideal.
A nonzero element $m\in M$ is called
\emph{left} (respectively, \emph{right})
\emph{annihilating} if
\[
mN=\{z\}
\quad
(\text{respectively},\ Nm=\{z\}).
\]
If $m$ is both left and right
annihilating, we say that $m$ is
\emph{annihilating}.

A semigroup $S$ with zero element $z$
is called \emph{nilpotent} if there
exists a positive integer $k$ such that
\[
S^k=\{z\}.
\]
The least such integer $k$ is called
the \emph{nilpotency degree} of $S$.

Then, for every nonzero element
$s\in S\setminus\{z\}$, there exists
an integer $1<k'\leq k$ such that
\[
s^{k'}=z
\quad\text{and}\quad
s^{k'-1}\neq z.
\]
We call $k'$ the \emph{nilpotency degree}
of $s$. Note that the elements $s^i$,
for $1\leq i\leq k'-1$, are pairwise
distinct.
Otherwise, if $s^{i_1} = s^{i_2}$ for some integers $i_1 \neq i_2$ with $i_1, i_2 < k'$, then
\[
s^{k'-1} = s^{i_1} s^{k'-1-i_1} = s^{i_2} s^{k'-1-i_1} = s^{k''},
\]
for some $k'' > k'-1$, which contradicts $s^{k''} = z$ and $s^{k'-1} \neq z$. We say that $k'$ is the \emph{nilpotency degree} of the element $s$.


\subsection{Frobenius algebras}
A finite-dimensional algebra $\Lambda$
over a field $K$ is called \emph{Frobenius}
if there exists a $K$-linear map
$\lambda:\Lambda\to K$ such that
$\ker(\lambda)$ contains no nonzero
left or right ideal
\cite[Definition~1.6]{Benson-Rep-coh}.
A $K$-linear map $\lambda$ satisfying
this property is called a
\emph{Frobenius form}.

The definition of a Frobenius algebra
is equivalent to the existence of a
left $\Lambda$-module isomorphism
\[
{}_{\Lambda}\Lambda
\cong
\mathrm{Hom}_K(\Lambda_{\Lambda},K)
\]
\cite[Theorem~3.15]{LamTY}.
Equivalently, there is an isomorphism
of right $\Lambda$-modules
\[
\Lambda_{\Lambda}
\cong
\mathrm{Hom}_K({}_{\Lambda}\Lambda,K),
\]
see, for example,
\cite[Exercise~31.(5.3)]{MR1245487}.
A finite direct product of
finite-dimensional $K$-algebras is
Frobenius if and only if each of its
factors is Frobenius.

A ring $R$ is called \emph{right self-injective}
if it is injective as a right regular
$R$-module.
Following Lam \cite[Ch.~15--16]{LamTY},
a ring $R$ is called
\emph{quasi-Frobenius (QF)} if it is
right noetherian and right self-injective.
An artinian QF ring $R$ is said to be
\emph{Frobenius} if its socle is
isomorphic to its semisimple top
as a right $R$-module, that is,
\[
\soc(R_R)\cong(R/\rad(R))_R,
\]
where $\soc(R_R)$ denotes the socle
of the right $R$-module $R_R$ and
$\rad(R)$ is the Jacobson radical of $R$.
Equivalently, one may require
\[
\soc({}_R R)\cong{}_R(R/\rad(R)),
\]
since for a QF ring the left and right
conditions are equivalent.
If $R$ is a finite-dimensional algebra
over a field $K$, then $R$ is a
Frobenius ring if and only if it is
a Frobenius $K$-algebra
\cite[Theorem~16.21]{LamTY}.

\subsection{The determinant of a based algebra}
For standard notation and terminology relating to finite-dimensional algebras, the reader is referred to \cite{Assem-Ibrahim, Benson-Rep-coh}.

Let $K$ be a field. By a \emph{based algebra} we mean a finite-dimensional $K$-algebra $A$ together 
with a distinguished basis $B$. We often write $(A,B)$ for this pair. 
The multiplication on $A$ is determined by its structure constants with respect to $B$, defined by
\[
bb' = \sum_{b'' \in B} c_{b'',b,b'}\, b'',
\]
where $b,b' \in B$ and $c_{b'',b,b'} \in K$.

Let $X_B = \{x_b \mid b \in B\}$ be a set of variables in bijection with $B$. 
The \emph{Cayley table} of $(A,B)$ is the $B \times B$ matrix over $K[X_B]$ given by
\[
C(A,B)_{b,b'} = \sum_{b'' \in B} c_{b'',b,b'}\, x_{b''}.
\]
Matrices obtained by specializing $C(A,B)$ at elements of $K^B$ are called 
\emph{paratrophic matrices} (following Frobenius). Thus, $C(A,B)$ is the generic 
paratrophic matrix.
We define
\[
\theta_{(A,B)} = \det C(A,B)
\]
as an element of $K[X_B]$. Then $\theta_{(A,B)}$ is either identically zero 
or a homogeneous polynomial of degree $|B|$.
We say that $\theta_{(A,B)}$ is \emph{identically zero over $K$}, and write
\[
\theta_{(A,B)} \equiv 0 \quad \text{in } K[X_B],
\]
if it is the zero polynomial in $K[X_B]$, that is, if all of its coefficients vanish in $K$. 
Otherwise, we say that $\theta_{(A,B)}$ is \emph{not identically zero}.

Let $S$ be a finite semigroup. The semigroup $K$-algebra $KS$ consists of all formal sums
\[
\sum_{s \in S} \lambda_s s,
\]
where $\lambda_s \in K$. Addition is defined componentwise, and multiplication is induced by the
semigroup operation on $S$, namely
\[
\left( \sum_{s \in S} \lambda_s s \right)
\left( \sum_{t \in S} \mu_t t \right)
=
\sum_{s,t \in S} \lambda_s \mu_t (st).
\]
Then $KS$ is a finite-dimensional $K$-algebra with basis $S$.

Let $X_S = \{ x_s \mid s \in S \}$ be a set of variables in bijection with $S$.
The multiplication of $S$ can be encoded in the \emph{Cayley matrix}
\[
C(S) = \big( x_{st} \big)_{s,t \in S},
\]
which is an $|S| \times |S|$ matrix with entries in the polynomial ring $K[X_S]$.
The polynomial $\theta_S$, in the case $K = \mathbb{C}$, is called the 
\emph{semigroup determinant} (or \emph{Dedekind--Frobenius semigroup determinant}) of $S$. 
We shall continue to refer to $\theta_S$ as the \emph{semigroup determinant} for an arbitrary fixed field $K$.
For more details, see \cite{Frobenius1903theorie}, \cite[Chapter~16]{Okn}, and \cite{Ste-Fac-det}.

As we mentioned on the previous subsection, a finite-dimensional unital $K$-algebra $A$ is called \emph{Frobenius} if there exists 
a linear map $\lambda : A \to K$ (called a Frobenius form) such that the bilinear form
\[
(a,b) \mapsto \lambda(ab)
\]
is nondegenerate. Equivalently, $\ker \lambda$ contains no nonzero left or right ideal of $A$.

By \cite[Theorem~2.1]{Ste-Fac-det},
for a based algebra $(A,B)$ over
$\mathbb{C}$, we have
\[
\theta_{(A,B)}\not\equiv 0
\]
if and only if $A$ is a Frobenius
algebra (and, in particular, unital).
This result may be viewed as an
instance of Frobenius's criterion
(cf.\ \cite[\S16.82]{LamTY}), which
predates the modern definition of
Frobenius algebras.

In the remainder of this paper, we restrict
our attention to algebras over $\mathbb{C}$.


Suppose that $S$ has a zero element $z$.
Let $\widetilde{X}=X_{S\setminus\{z\}}$
if $S$ is understood.
By \cite[Proposition~2.7]{Ste-Fac-det}
(see also \cite{Wood}), there is a
$\mathbb{C}$-algebra isomorphism
\[
\mathbb{C}S\cong
\mathbb{C}_0S\times\mathbb{C}z,
\]
sending $s\in S\setminus\{z\}$ to
$(s,z)$ and $z$ to $(0,z)$.
Put $y_s=x_s-x_z$ for $s\neq z$ and
let $Y=\{y_s\mid s\in S\setminus\{z\}\}$.
Then
\[
\theta_S(X)=x_z\widetilde{\theta}_S(Y).
\]





For a semigroup $S$, a
\emph{twisted semigroup algebra} of $S$
over $\mathbb{C}$ is a $\mathbb{C}$-algebra
with basis $\{\overline{s}\mid s\in S\}$
such that
\[
\overline{s}\cdot\overline{t}
=c(s,t)\overline{st},
\]
where $c:S\times S\to\mathbb{C}^{\times}$
is a $2$-cocycle, that is,
\[
c(s,t)c(st,u)=c(t,u)c(s,tu)
\qquad(s,t,u\in S).
\]
We denote this algebra by $\mathbb{C}(S,c)$.
If $S$ is a semigroup with zero $z$,
a \emph{twisted contracted semigroup algebra}
of $S$ over $\mathbb{C}$ is a
$\mathbb{C}$-algebra with basis
$\{\overline{s}\mid s\in S\setminus\{z\}\}$
such that
\[
\overline{s}\cdot\overline{t}
=
\begin{cases}
c(s,t)\overline{st},&\text{if }st\neq z,\\
0,&\text{if }st=z,
\end{cases}
\]
where
\[
c:\{(s,t)\in S\times S\mid st\neq z\}
\longrightarrow\mathbb{C}^{\times}
\]
satisfies
\[
c(s,t)c(st,u)=c(t,u)c(s,tu)
\]
whenever $stu\neq z$.
We call $c$ a twisting function and
denote this algebra by $\mathbb{C}_0(S,c)$.


\subsection{Semigroup Algebras of Finite Semigroups with Central Idempotents}
\label{SemAlgebraCentralIdem}

In this subsection, we recall the results
of Steinberg from Section~6 of
\cite{Ste-Fac-det} concerning the structure
of semigroup algebras of finite semigroups
with central idempotents that hold without
assuming commutativity.

Let $S$ be a finite semigroup such that
$S^2=S$ and $E(S)$ is contained in the
center of $S$, that is,
\[
es=se
\qquad(e\in E(S),\ s\in S).
\]
Since $E(S)$ is commutative, it is a meet-semilattice with respect to the ordering \(e \leq f\) if $ef = e$.
For $s \in S$, the set
\[
\{\, e \in E(S) \mid se = s \,\}
\]
is a nonempty subsemigroup of $E(S)$ and hence possesses a unique
minimal element, which we denote by $s^{+}$.
Note that $e^{+} = e$ for all $e \in E(S)$.
We define an equivalence relation on $S$ by
\[
s \sim t
\quad \text{if and only if} \quad
s^{+} = t^{+}.
\]
Let $\widetilde{H}_s$ denote the equivalence class of $s \in S$ (this is the $\widetilde{\HH}$-class of $s$ in the sense of Fountain et al.~\cite{Fou-Gom-Gou}).
The idempotent $s^{+}$ is the unique idempotent contained in $\widetilde{H}_s$.

Let $e \in E(S)$. The maximal subgroup of $S$ at $e$,
denoted by $G_e$, is the group of units of $eSe$.
Define
\[
I_e = \{\, s \in S \mid s^{+} < e \,\}.
\]
Then $I_e$ is an ideal of $S$, and $I_e = \emptyset$ if and only if
\[
eSe = G_e = \widetilde{H}_e.
\]

We define
\[
\widetilde{H}_e^{0} =
\begin{cases}
eSe/I_e, & \text{if } I_e \neq \emptyset, \\[0.8ex]
G_e \cup \{z\}, & \text{if } I_e = \emptyset,
\end{cases}
\]
where $z$ is an adjoined zero (note that $\widetilde{H}_e = G_e$
when $I_e = \emptyset$).

Then $\widetilde{H}_e^{0}$ is a monoid with identity $e$ and may be
identified with $\widetilde{H}_e \cup \{z\}$, where $z$ is a zero
element. For $a,b \in \widetilde{H}_e$, the multiplication is given by
\[
a \cdot b =
\begin{cases}
ab, & \text{if } ab \in \widetilde{H}_e, \\[0.6ex]
z, & \text{otherwise}.
\end{cases}
\]
As no confusion will arise, we simply write $ab$ instead of
$a \cdot b$.

The group of units of $\widetilde{H}_e^{0}$ is $G_e$, and every
nonunit element of $\widetilde{H}_e^{0}$ is nilpotent. 
By \cite[Theorem 6.5]{Ste-Fac-det}, the mapping
\begin{equation}\label{Thm6.5}
Z : \mathbb{C}S \longrightarrow \prod_{e \in E(S)}\mathbb{C}_0 \widetilde{H}_e^{\,0}
\end{equation}
given by \(Z(s) = \sum_{t \le s} t\ (s \in S)\)
is an isomorphism of $\mathbb{C}$-algebras. In particular, $\mathbb{C}S$ is unital.

Let $\mu$ denote the M\"obius function
of the partially ordered set $(S,\leq)$.
By M\"obius inversion, we have
\[
Z^{-1}(t)=\sum_{s\leq t}\mu(s,t)s
\qquad(t\in S).
\]

Let $x_s$ and $y_s$ denote the variables
associated with the natural bases of
$\mathbb{C}S$ and
$\prod_{e\in E(S)}
\mathbb{C}_0\widetilde{H}_e^{\,0}$,
respectively.

Define the $\mathbb{C}$-algebra
homomorphism
\[
\tau:\mathbb{C}[y_s\mid s\in S]
\longrightarrow
\mathbb{C}[x_s\mid s\in S]
\]
by
\[
\tau(y_t)=
\sum_{s\leq t}\mu(s,t)x_s
\qquad(t\in S).
\]

\begin{prop}\label{prop:determinant-Z}
With the above notation, we have
\[
\theta_S
=
\tau\left(
\prod_{e\in E(S)}
\widetilde{\theta}_{\widetilde{H}_e^{\,0}}
\right).
\]
\end{prop}

In (\ref{Thm6.5}), the algebra $\mathbb{C}S$ is isomorphic to a direct product of complex algebras of certain monoids with zero, where the submonoid obtained by removing the group of units is nilpotent. 


\section{Structural Properties of Monoids with
Frobenius Algebras}
\label{OrbitFrobenius}

By the decomposition in~\eqref{Thm6.5},
the study of the Frobenius property of
$\mathbb{C}S$ reduces to that of the
contracted monoid algebras
$\mathbb{C}_0\widetilde{H}_e^{\,0}$,
where $e\in E(S)$.
Recall that every nonunit element of
$\widetilde{H}_e^{\,0}$ is nilpotent.

Motivated by this decomposition, let $M$
be a finite monoid with zero $z$ and group
of units $G$. Write $M=G\sqcup N$, where
$N=M\setminus G$, and suppose that every
element of $N$ is nilpotent.

Put $A=\mathbb{C}_0M$ and $J=\mathbb{C}_0N$.
Since $J$ is nilpotent and
\[
A/J\cong\mathbb{C}G
\]
is semisimple by Maschke's theorem, we have
$J=\operatorname{Rad}(A)$.


As in the preceding section, let $M$ be a
finite monoid with zero $z$ and group of
units $G$. Write $M=G\sqcup N$, where
$N=M\setminus G$, and suppose that every
element of $N$ is nilpotent.

Let $\widehat{G}$ denote the group of
one-dimensional complex characters of $G$,
that is, group homomorphisms
\[
\chi:G\longrightarrow\mathbb{C}^{\times}.
\]
If $n=|G|$, then $\chi(g)^n=1$ for every
$g\in G$ and $\chi\in\widehat{G}$.

For each $m\in M$, let
\[
G_m=\{g\in G:gm=m\}
\]
denote the stabilizer of $m$ under the
left action of $G$ on $M$.

For each $\chi\in\widehat{G}$, define
\[
I_\chi=
\{m\in M\mid G_m\not\subseteq\ker\chi\}.
\]
Clearly, $I_\chi=\emptyset$ if $\chi$
is the trivial character $1_G$.
In the commutative case, $I_\chi$ is
a proper two-sided ideal of $M$ for
every nontrivial character
$\chi\in\widehat{G}$.

In Section~6 of Steinberg's paper, the
quotient monoid $M/G$ plays an important
role in the study of semigroup determinants
in the commutative case. Our aim is to
extend this approach to finite monoids
with central idempotents whose group of
units $G$ is abelian and satisfies
\[
GaGb=Gab \qquad (a,b\in M),
\]
and for which $I_\chi$ is a two-sided
ideal of $M$ for every nontrivial
character $\chi\in\widehat{G}$.

In this section, we investigate these two
structural conditions. We construct a
Frobenius counterexample showing that the
first condition does not follow from the
Frobenius property. For the second condition,
we establish sufficient conditions and
formulate an open problem. 

We also investigate the relationship between
the Frobenius property of $A$ and the ideal
property of $I_\chi$.
In particular, we establish several structural
results concerning the annihilating elements
of $N$, their $G$-orbits, their stabilizers,
and the left and right annihilators of $J$.
Furthermore, we obtain partial answers to
the open problem concerning the ideals
$I_\chi$ when $G$ is a cyclic group of
order $2$ or $4$.

In the next
section, we address the computation of
determinants under these two structural
assumptions.

Before proceeding, we briefly discuss
the restriction that the group of units
$G$ is abelian.

In the decomposition $M=G\sqcup N$,
if $N=\{z\}$, then the contracted
semigroup determinant of $M$ coincides
with the group determinant of $G$,
whose factorization is well known
even when $G$ is nonabelian.

More generally, starting with a finite
nonabelian group $G$ and successively
adjoining zero elements, we can compute
the resulting semigroup determinant
using the classical factorization of
the group determinant and the known
formula for adjoining a zero element.

However, there also exist finite monoids
with central idempotents and nonabelian
groups of units whose nonunits form a
nilpotent ideal containing nonzero
elements and whose contracted monoid
algebras are Frobenius.

The following example illustrates this
phenomenon. We present its Cayley table
together with its egg-box diagram.
\footnote{Here and throughout the paper,
a dot in a Cayley table denotes the zero
element of the semigroup.
The associativity of the multiplication
in the examples and the relevant
computations were verified using
programs written by the author in C\#.}

\begin{center}
\setlength{\tabcolsep}{3.5pt}
\begin{tabular}{c@{\qquad}c}
\begin{tabular}{c|ccccccc}
\textbf{$M$} 
& $x$ & $y$ & $z$ 
& $u$ & $w$ & $v$ 
& $q$\\ \hline
$x$ & $x$ & $y$ & $z$ & $u$ & $w$ & $v$ & $q$\\
$y$ & $y$ & $x$ & $v$ & $q$ & $w$ & $z$ & $u$\\
$z$ & $z$ & $q$ & $x$ & $v$ & $w$ & $u$ & $y$\\
$u$ & $u$ & $v$ & $q$ & $x$ & $w$ & $y$ & $z$\\
$w$ & $w$ & $w$ & $w$ & $w$ & .   & $w$ & $w$\\
$v$ & $v$ & $u$ & $y$ & $z$ & $w$ & $q$ & $x$\\
$q$ & $q$ & $z$ & $u$ & $y$ & $w$ & $x$ & $v$\\
\end{tabular}

&

\begin{tikzpicture}[
    x=1cm,y=1cm,
    baseline=(current bounding box.center)
]

\draw[blue!55,line width=0.55pt]
    (0,-0.7) -- (0,-1.3);
\draw[blue!55,line width=0.55pt]
    (0,-2.0) -- (0,-2.6);

\draw[line width=0.45pt]
    (-2.2,-0.7) rectangle (2.2,0);
\node at (0,-0.35)
    {${^*}x{\scriptstyle (=1)}
    \quad y\quad z\quad u\quad v\quad q$};

\draw[line width=0.45pt]
    (-0.8,-2.0) rectangle (0.8,-1.3);
\node at (0,-1.65)
    {$w$};

\draw[line width=0.45pt]
    (-0.8,-3.3) rectangle (0.8,-2.6);
\node at (0,-2.95)
    {${^*}t{\scriptstyle (=0)}$};

\end{tikzpicture}
\end{tabular}
\end{center}

As illustrated by the egg-box diagram,
the Green's $\mathcal{D}$-classes of $M$
are $G$, $\{w\}$, and $\{0\}$, where
\[
G=\{x,y,z,u,v,q\}\cong S_3.
\]
The nilpotent ideal is $N=\{0,w\}$,
with $w^2=0$.

Note that this monoid is not obtained
by successively adjoining zero elements
to the nonabelian group $G$, since
in such a construction the first
adjoined zero would remain idempotent,
whereas here $w^2=0\neq w$.

A direct computation shows that the
contracted semigroup determinant of $M$
is nonzero, and hence $\mathbb{C}_0M$
is a Frobenius algebra.

Nevertheless, since our aim is to extend
the approach developed by Steinberg in
the commutative case, we restrict our
attention in this section to finite
monoids whose groups of units are
abelian.

Following Steinberg's approach in the
commutative case, we use the representation
theory of $G$. Since $G$ is a finite
abelian group, all its irreducible complex
representations are one-dimensional and
correspond to the characters in
$\widehat{G}$.

For each $\chi\in\widehat{G}$, define
\[
e_{\chi}
=
\frac{1}{|G|}
\sum_{g\in G}\overline{\chi(g)}g
\in\mathbb{C}G.
\]
The elements $e_{\chi}$ are pairwise
orthogonal primitive idempotents of
$\mathbb{C}G$, and
\[
1=\sum_{\chi\in\widehat{G}}e_{\chi}.
\]

%
%

Since $\mathbb{C}G\subseteq\mathbb{C}_0M$,
the orthogonal idempotents $e_\chi$ belong
to $\mathbb{C}_0M$. However, unlike the
commutative case, these idempotents need
not be central in $\mathbb{C}_0M$.
Consequently, the direct product
decomposition in Steinberg's equation
(6.1) does not necessarily hold.

Nevertheless, we obtain the following
isomorphism of $\mathbb{C}$-vector spaces:
\begin{equation}\label{eq:character-bimodule-decomposition}
\mathbb{C}_0M
\cong
\bigoplus_{\chi,\psi\in\widehat{G}}
e_\chi\mathbb{C}_0M e_\psi.
\end{equation}
Indeed, for every $a\in\mathbb{C}_0M$,
\[
a=
\sum_{\chi,\psi\in\widehat{G}}
e_\chi a e_\psi,
\]
and the orthogonality relations
\(e_\chi e_\psi=
\delta_{\chi,\psi}e_\chi\)
show that this sum is direct.
Thus, the isomorphism is given by
\[
a\longmapsto
(e_\chi a e_\psi)_{\chi,\psi}.
\]
%

Moreover, this decomposition yields an
isomorphism of $\mathbb{C}$-algebras
when the right-hand side is equipped
with the following multiplication:
for $a=(a_{\chi,\psi})_{\chi,\psi}$ and
$b=(b_{\chi,\psi})_{\chi,\psi}$, we define
\[
ab
=
\left(
\sum_{\varphi\in\widehat{G}}
a_{\chi,\varphi}b_{\varphi,\psi}
\right)_{\chi,\psi}.
\]
%
%

Since every element of $N$ is nilpotent,
we have
\[
Mm=Mm' \iff Gm=Gm'.
\]
Indeed, suppose that $Mm=Mm'$.
Then $m=am'$ and $m'=bm$ for some
$a,b\in M$, so that $m=abm$.
If $ab\notin G$, then $ab$ is nilpotent,
and hence $m=(ab)^km=z$ for sufficiently
large $k$.
Thus, if $m\neq z$, necessarily
$a,b\in G$, giving $Gm=Gm'$.
If $m=z$, then $m'=z$, and the equality
also holds.
The converse is immediate.

Fix, once and for all, representatives
$m_1,\ldots,m_r$ of the $G$-orbits on
$M\setminus\{z\}$, with $m_1=1$.
Whenever $m_im_j\neq z$, define $f(i,j)$
by
\[
m_im_j\in Gm_{f(i,j)}.
\]
For each $i$, put
\[
G_i=G_{m_i}.
\]

In the following two subsections, we
investigate the well-definedness of
multiplication on $M/G$ and the
two-sided ideal property of $I_\chi$
in the noncommutative setting.

\subsection{Well-Definedness of the Quotient Monoid $M/G$}
\label{QuotientWellDefined}

We first investigate whether the
construction of the quotient monoid $M/G$
remains valid for finite monoids with
central idempotents, particularly when
their contracted monoid algebras are
Frobenius.

When $M$ is commutative, the set
\[
M/G=\{Gm\mid m\in M\}
\]
is a monoid under the multiplication
\[
(Gm_1)(Gm_2)=G(m_1m_2),
\]
and the canonical map
\[
M\longrightarrow M/G,\qquad
m\longmapsto Gm
\]
is a surjective monoid homomorphism.

For a noncommutative monoid $M$, however,
the multiplication
\[
(Gm_1)(Gm_2)=G(m_1m_2)
\]
need not be well-defined, even when all
idempotents of $M$ are central and
$\kk_0M$ is Frobenius.

We first characterize the well-definedness
of multiplication on $M/G$ in terms of
the interaction between left $G$-orbits
and right multiplication by elements
of $G$. We then construct a counterexample
showing that the centrality of idempotents
and the Frobenius property do not suffice
to guarantee this condition.

\begin{prop}\label{prop:quotient-well-defined}
Let $M$ be a monoid with group of units $G$.
Then the multiplication
\[
(Ga)(Gb)=Gab
\]
on the set of left $G$-orbits
\(M/G=\{Ga\mid a\in M\}\)
is well-defined if and only if
\[
Gag=Ga
\]
for every $a\in M$ and $g\in G$.
\end{prop}

\begin{proof}
Suppose that multiplication on $M/G$
is well-defined. Since $Gg=G1$ for
every $g\in G$, we have
\[
Gag=(Ga)(Gg)=(Ga)(G1)=Ga.
\]

Conversely, suppose that $Gag=Ga$
for every $a\in M$ and $g\in G$.
Let $a'\in Ga$ and $b'\in Gb$.
Then $a'=ha$ and $b'=gb$ for some
$h,g\in G$.
Consequently,
\[
Ga'b'
=G(ha)(gb)
=G(ag)b
=Gab,
\]
where the last equality follows from
$Gag=Ga$.
Thus the product is independent of the
chosen representatives, and hence
multiplication on $M/G$ is well-defined.
\end{proof}

Let $\kk$ be a field. The following
proposition provides a sufficient criterion
for the contracted monoid algebra $\kk_0M$
to be Frobenius, based on a matrix
determined by the multiplication in $M$.

\begin{prop}\label{prop:coefficient-matrix}
Let $M$ be a finite monoid with zero $z$,
and let $b\in M\setminus\{z\}$.
Put $A=\kk_0M$ and define the matrix
\[
B_b=(\beta_{x,y})_{x,y\in M\setminus\{z\}},
\]
where
\[
\beta_{x,y}=
\begin{cases}
1,&xy=b,\\
0,&xy\neq b.
\end{cases}
\]

If
\(\det B_b\neq0,\)
then $A$ is a Frobenius algebra.
\end{prop}

\begin{proof}
Define a $\kk$-linear functional
\(\lambda:A\longrightarrow\kk\)
by
\[
\lambda(x)=
\begin{cases}
1,&x=b,\\
0,&x\neq b,
\end{cases}
\qquad x\in M\setminus\{z\}.
\]

Consider the associative bilinear form
\[
B(\alpha,\beta)=\lambda(\alpha\beta),
\qquad \alpha,\beta\in A.
\]
With respect to the basis
$M\setminus\{z\}$ of $A$, the matrix
of this form is precisely $B_b$.
Since $\det B_b\neq0$, the form is
nondegenerate. Therefore $A$ is
Frobenius.
\end{proof}

\begin{rmk}
Suppose, in addition, that $G$ is the group
of units of $M$ and that $N=M\setminus G$
is a nilpotent ideal.

If $\det B_b\neq0$, then $b$ is a nonzero
annihilating element of $N$, that is,
\[
Nb=bN=\{z\}.
\]

Indeed, suppose that $yb\neq z$ for some
$y\in N$. Since $B_b$ is invertible,
its column indexed by $yb$ is nonzero.
Hence there exists $x\in M\setminus\{z\}$
such that
\[
xyb=b.
\]
As $xy\in N$, we obtain
\[
(xy)^k b=b
\]
for every $k\geq1$, contradicting the
nilpotency of $N$. Thus $Nb=\{z\}$.
A symmetric argument gives $bN=\{z\}$.

We claim that the nonzero annihilating
elements of $N$ are precisely those in
the $G$-orbit $Gb$.

First, every element of $Gb$ is a nonzero
annihilating element of $N$, since $N$ is
an ideal and $Nb=bN=\{z\}$.

Now  $c$ be any nonzero annihilating element
of $N$. Since $B_b$ is invertible,
its column indexed by $c$ is nonzero.
Hence there exists $x\in M\setminus\{z\}$
such that
\(xc=b.\)
Since $Nc=\{z\}$, necessarily $x\in G$.
Consequently,
\[
c=x^{-1}b\in Gb.
\]

Therefore, the set of nonzero annihilating
elements of $N$ is exactly $Gb$.
In particular, $b$ need not be the unique
such element.

Moreover, the elements of $Gb$ are pairwise
distinct. Indeed, if $gb=b$ for some $g\in G$,
then the rows of $B_b$ indexed by $1$ and
$g^{-1}$ coincide, contradicting invertibility
unless $g=1$. Consequently,
\[
|Gb|=|G|.
\]

Therefore, the set of nonzero annihilating
elements of $N$ is exactly $Gb$, and its
cardinality is $|G|$.
In particular, $b$ need not be the unique
such element.
\end{rmk}

We now construct a finite monoid with central
idempotents whose contracted monoid algebra
is Frobenius over every field, but for which
the multiplication on $M/G$ is not well-defined.

The construction begins with a commutative
nilpotent semigroup and extends it by an
involutive automorphism.

Let $T$ be the commutative monoid with zero $0$, identity $1$, and elements
\[
T=\{1,r,s,r^2,rs,r^3,r^2s,b,0\}\ \text{where}\ b=r^3s.
\]
Its multiplication is specified by the following
Cayley table on the eight nonzero elements.
\[
\renewcommand{\arraystretch}{1.15}
\begin{array}{c|cccccccc}
 &1&r&s&r^2&rs&r^3&r^2s&b\\\hline
1&1&r&s&r^2&rs&r^3&r^2s&b\\
r&r&r^2&rs&r^3&r^2s&\cdot&b&\cdot\\
s&s&rs&r^2&r^2s&r^3&b&\cdot&\cdot\\
r^2&r^2&r^3&r^2s&\cdot&b&\cdot&\cdot&\cdot\\
rs&rs&r^2s&r^3&b&\cdot&\cdot&\cdot&\cdot\\
r^3&r^3&\cdot&b&\cdot&\cdot&\cdot&\cdot&\cdot\\
r^2s&r^2s&b&\cdot&\cdot&\cdot&\cdot&\cdot&\cdot\\
b&b&\cdot&\cdot&\cdot&\cdot&\cdot&\cdot&\cdot
\end{array}
\]

The rows and columns corresponding to $1$ and $0$ are
determined by their roles as the identity and zero
elements, respectively. In particular,
\[
r^2=s^2,\qquad r^4=s^4=0,\qquad
r^3s=rs^3=b.
\]

This monoid is obtained by adjoining an identity
element to a commutative nilpotent semigroup arising
from the classification in
\cite[Theorem~4.12]{Sha-For1}.
More precisely, taking
\[
k=k'=4,\qquad l_r=l_s=1,
\]
the additional identities in that theorem reduce to
$r^2=s^2$, while the common identities give
\[
r^4=s^4=0,\qquad r^2s^2=0,\qquad
r^3s=rs^3=b.
\]
The corresponding semigroup has a nonzero determinant,
and hence its contracted semigroup algebra is
Frobenius.

We now extend $T$ by adjoining an element $w$ such that
$w^2=1$. Our aim is to obtain a noncommutative monoid
in which $Ga\neq G(aw)$ for some $a\in T$, where
$G=\{1,w\}$.

To ensure associativity, we let $w$ act on $T$ through
an involutive automorphism. Since the multiplication
table of $T$ is symmetric under exchanging $r$ and $s$,
we consider the map $\varphi:T\to T$ defined by
\[
\begin{aligned}
&\varphi(r)=s,\qquad \varphi(s)=r,\\
&\varphi(r^2)=r^2,\qquad \varphi(rs)=rs,\\
&\varphi(r^3)=r^2s,\qquad
\varphi(r^2s)=r^3,\\
&\varphi(1)=1,\qquad
\varphi(b)=b,\qquad
\varphi(0)=0.
\end{aligned}
\]
The map $\varphi$ is an involutive automorphism of $T$.
Indeed, the multiplication table is invariant under
the simultaneous exchanges
\[
r\longleftrightarrow s,\qquad
r^3\longleftrightarrow r^2s,
\]
with all other elements fixed. Consequently,
$\varphi(xy)=\varphi(x)\varphi(y)$ for all $x,y\in T$.
Moreover, $\varphi^2=\operatorname{id}_T$, so $\varphi$
is bijective.

We define
\[
wx=\varphi(x)w \qquad (x\in T)
\]
so that $w$ acts on $T$ through the automorphism
$\varphi$. In particular,
\[
wr=sw,\qquad ws=rw,\qquad wb=bw\ne b.
\]
To obtain an associative multiplication satisfying
these relations, we form the semidirect product
$T\rtimes_\varphi G$, where $G$ acts on $T$ via
$\varphi_1=\operatorname{id}_T$ and
$\varphi_w=\varphi$. Its multiplication is defined by
\[
(x,u)(y,v)=(x\varphi_u(y),uv).
\]
Since
\[
\varphi_u(yz)=\varphi_u(y)\varphi_u(z)
\quad\text{and}\quad
\varphi_{uv}=\varphi_u\circ\varphi_v
\]
for all $u,v\in G$ and $y,z\in T$,
the multiplication in $T\rtimes_\varphi G$
is associative.

The set $\{(0,1),(0,w)\}$ is a two-sided ideal.
Identifying its two elements gives a monoid $M$
with zero. Thus
\[
M=\{x,xw:x\in T\setminus\{0\}\}\cup\{0\},
\qquad |M|=17.
\]

For $x,y\in T\setminus\{0\}$ and
$\epsilon,\delta\in\{0,1\}$, multiplication in $M$
is given by
\[
(xw^\epsilon)(yw^\delta)
=
\begin{cases}
x\varphi^\epsilon(y)
w^{(\epsilon+\delta)\bmod 2},
& x\varphi^\epsilon(y)\ne 0,\\
0,
& x\varphi^\epsilon(y)=0.
\end{cases}
\]
Let $N=M\setminus G$. Then $N$ is a
nilpotent ideal, and its nonzero
annihilating elements are precisely
$b$ and $bw$. In particular,
\[
Nb=bN=N(bw)=(bw)N=\{0\},
\]
and
\[
Gb=\{b,bw\}.
\]

Taking $a=r$, we have
\[
Gr=\{r,wr\}=\{r,sw\},\qquad
G(rw)=\{rw,wrw\}=\{rw,s\}.
\]
All four displayed elements are distinct in $M$, hence
\(Gr\ne G(rw).\)

Order the nonzero elements as
\[
\begin{split}
\mathcal O=(1,r,s,r^2,rs,r^3,r^2s,b,w,rw,sw,r^2w,rsw,r^3w,r^2sw,bw).
\end{split}
\]
Define the $16\times16$ matrix $B$ by
\[
B_{x,y}=\begin{cases}1,&xy=b,\\0,&xy\ne b.\end{cases}
\]
The unique nonzero entry in each row is given below.
\[
\begin{array}{c|c@{\qquad\qquad}c|c}
\text{row}&\text{column}&\text{row}&\text{column}\\\hline
1&b&w&bw\\
r&r^2s&rw&r^3w\\
s&r^3&sw&r^2sw\\
r^2&rs&r^2w&rsw\\
rs&r^2&rsw&r^2w\\
r^3&s&r^3w&rw\\
r^2s&r&r^2sw&sw\\
b&1&bw&w
\end{array}
\]
Each column also occurs exactly once. Consequently $B$ is a permutation matrix.
Its permutation consists of eight disjoint transpositions, so
\[
\det B=(-1)^8=1.
\]
Since $\det B=1$, the coefficient-matrix
criterion (Proposition~\ref{prop:coefficient-matrix})
shows that $\kk_0M$ is a Frobenius algebra
over every field $\kk$.

\begin{thm}
There exists a finite monoid $M$ with zero and
group of units $G=\{1,w\}$ such that
\[
w^2=1,\qquad bw=wb\ne b,
\]
and the contracted monoid algebra $\kk_0M$
is Frobenius over every field $\kk$, but
\[
Gr\ne G(rw)
\]
for some $r\in M$.
\end{thm}

\begin{proof}
Take the monoid $M$ constructed above.
We have shown that
\[
Gr=\{r,sw\}\neq\{rw,s\}=G(rw).
\]
Moreover, the coefficient-of-$b$ matrix
is a permutation matrix with determinant $1$.
By Proposition~\ref{prop:coefficient-matrix},
the contracted monoid algebra $\kk_0M$
is Frobenius over every field $\kk$.
\end{proof}

\begin{rmk}
The determinant computed above is that of
the coefficient-of-$b$ matrix $B$, rather
than the generic contracted semigroup
determinant
\[
\theta_M=\det(X_{xy})_{x,y\in M\setminus\{0\}}.
\]
However, specializing $X_b=1$ and
$X_x=0$ for every $x\neq b$ gives
\[
\theta_M\big|_{X_b=1,\;X_x=0\;(x\neq b)}
=\det B=1.
\]
Consequently, $\theta_M$ is not the zero
polynomial.
\end{rmk}

Even when multiplication on $M/G$ is
well-defined, the resulting quotient
monoid need not be commutative, as the
following example illustrates.

\begin{example}\label{ExCentralIdemNonCom}
Let \(M=\{x,y,z,u,t,w\}\)
be the semigroup with zero $x$ and multiplication table
\begin{center}
\setlength{\tabcolsep}{4pt}
\begin{tabular}{c@{\qquad}c}

\begin{tabular}{c|ccccc}
\textbf{$M$}
& $y$ & $z$ & $u$ & $t$ & $w$\\ \hline
$y$ & .   & .   & .   & $y$ & $y$\\
$z$ & .   & $y$ & .   & $z$ & $z$\\
$u$ & .   & $y$ & $y$ & $u$ & $u$\\
$t$ & $y$ & $z$ & $u$ & $t$ & $w$\\
$w$ & $y$ & $z$ & $u$ & $w$ & $t$\\
\end{tabular}

&

\begin{tikzpicture}[
    x=1cm,y=0.65cm,
    baseline=(current bounding box.center)
]

\draw[blue!55,line width=0.55pt]
    (0,-5.1) -- (0,-6.3);
\draw[blue!55,line width=0.55pt]
    (-1.08,-3) -- (-0.295,-4.2);
\draw[blue!55,line width=0.55pt]
    (1.08,-3) -- (0.295,-4.2);
\draw[blue!55,line width=0.55pt]
    (-0.295,-0.9) -- (-1.08,-2.1);
\draw[blue!55,line width=0.55pt]
    (0.295,-0.9) -- (1.08,-2.1);

\draw[line width=0.45pt]
    (-1.275,-0.9) rectangle (1.275,0);
\node[inner sep=0pt] at (0,-0.45)
    {${^*}t{\scriptstyle (=1)}\qquad w$};

\draw[line width=0.45pt]
    (-2.2,-3) rectangle (-0.55,-2.1);
\node[inner sep=0pt] at (-1.375,-2.55)
    {$z$};

\draw[line width=0.45pt]
    (0.55,-3) rectangle (2.2,-2.1);
\node[inner sep=0pt] at (1.375,-2.55)
    {$u$};

\draw[line width=0.45pt]
    (-0.825,-5.1) rectangle (0.825,-4.2);
\node[inner sep=0pt] at (0,-4.65)
    {$y$};

\draw[line width=0.45pt]
    (-0.9,-7.2) rectangle (0.9,-6.3);
\node[inner sep=0pt] at (0,-6.75)
    {${^*}x{\scriptstyle (=0)}$};

\end{tikzpicture}
\end{tabular}
\end{center}

Then \(E(M)=\{x,t\},\)
and both idempotents are central. In particular, $M$ is a finite semigroup with central idempotents, although $M$ is not commutative; indeed,
\[
zu=x\neq y=uz.
\]

The element $t$ is the identity of $M$, and
\(s^{+}=t\)
for every $s\in M\setminus\{x\}$. Hence
\[
\widetilde H_t=\{y,z,u,t,w\}
\]
and
\(I_t=\{x\}.\)
Thus $\widetilde H_t^0$ can be identified with $M$. Put
\(M=\widetilde H_t^0.\)

The group of units of $M$ is
\(G=\{t,w\},\)
with $w^2=t$. Moreover, every element of $M\setminus G$ is nilpotent. Indeed,
\[
y^2=x,\qquad z^2=y,\qquad u^2=y,
\]
and hence $z^4=u^4=x$.

Consider now
\[
M/G=\{Gm\mid m\in M\}.
\]
Since
\[
Gy=\{y\},\qquad
Gz=\{z\},\qquad
Gu=\{u\},\qquad
Gx=\{x\},
\]
we have
\[
M/G=\{G,Gy,Gz,Gu,Gx\}.
\]
In this example, the multiplication
\[
Gm_1\cdot Gm_2=Gm_1m_2
\]
is well-defined. Notice, however, that $M/G$ is not commutative, since
\[
Gz\cdot Gu=G(zu)=Gx,
\]
whereas
\[
Gu\cdot Gz=G(uz)=Gy.
\]
Thus the quotient construction can remain well-defined beyond the commutative setting, even though the resulting quotient monoid need not be commutative.
\end{example}


\subsection{Structural Properties and the Ideals $I_\chi$}
\label{CharacterIdeals}

In view of the counterexample constructed
in the preceding subsection, we now
restrict our attention to finite monoids
with central idempotents for which
multiplication on $M/G$ is well-defined.

We first present two examples of monoids
with central idempotents whose contracted
semigroup algebras are Frobenius, although
their groups of units do not centralize $N$.
We then examine their structural properties
and establish sufficient conditions for
$I_\chi$ to be a two-sided ideal of $M$.
This leads to an open problem concerning
the relationship between the Frobenius
property and the ideal property of $I_\chi$.

In the next section, we establish a theorem
and apply it to compute explicitly the
contracted semigroup determinants of these
two examples.

\begin{example}\label{Ex1}
Let $M_1=\{0,y,z,u,t,w,v\}$ be the monoid
defined by the following multiplication table.


\begin{center}
\setlength{\tabcolsep}{4pt}
\begin{tabular}{c@{\qquad}c}

\begin{tabular}{c|cccccc}
\textbf{$M_1$}
& $y$ & $z$ & $u$ & $t$ & $w$ & $v$\\ \hline
$y$ & .   & .   & .   & $y$ & $z$ & $u$\\
$z$ & .   & .   & .   & $z$ & $u$ & $y$\\
$u$ & .   & .   & .   & $u$ & $y$ & $z$\\
$t$ & $y$ & $z$ & $u$ & $t$ & $w$ & $v$\\
$w$ & $u$ & $y$ & $z$ & $w$ & $v$ & $t$\\
$v$ & $z$ & $u$ & $y$ & $v$ & $t$ & $w$\\
\end{tabular}

&

\begin{tikzpicture}[
    scale=0.72,
    baseline=(current bounding box.center)
]

\draw[blue!55,line width=0.55pt]
    (0,-0.9)--(0,-1.7);

\draw[blue!55,line width=0.55pt]
    (0,-2.6)--(0,-3.4);

\draw (-1.7,-0.9) rectangle (1.7,0);
\node at (0,-0.45)
    {$t\,{\scriptstyle (=1)}\quad w\quad v$};

\draw (-1.7,-2.6) rectangle (1.7,-1.7);
\node at (0,-2.15)
    {$y\quad z\quad u$};

\draw (-0.7,-4.3) rectangle (0.7,-3.4);
\node at (0,-3.85) {$0$};

\end{tikzpicture}
\end{tabular}
\end{center}

The group of units is
\(G=\{t,w,v\}\cong C_3,\)
with identity $t$, and
\(N=\{0,y,z,u\}\)
is a nilpotent ideal satisfying $N^2=\{0\}$.
Notice that
\(wy=u\neq z=yw.\)
Thus the group of units does not commute
with every element of $N$.
As illustrated by the egg-box diagram to the right of the
Cayley table, the Green's $\mathcal{D}$-classes are
\(G, \{y,z,u\}, \{0\}.\)


Since no nonzero element of $N$ is fixed
by $w$, and $G=\langle w\rangle$, we have
\(I_\chi=\{0\}\)
for every nontrivial character
$\chi\in\widehat{G}$.
Thus $I_\chi$ is a two-sided ideal of $M_1$.

From the Cayley table, we see that
\[
Gy=yG=Gz=zG=Gu=uG=\{y,z,u\}.
\]
Thus $Ga=aG$ for every $a\in M_1$,
and consequently
\[
GaGb=Gab \qquad (a,b\in M_1).
\]
\end{example}

\begin{example}\label{Ex2}
Let $M_2=\{0,y,z,u,t,w,v,q\}$ be the monoid
defined by the following multiplication table.


\begin{center}
\setlength{\tabcolsep}{4pt}
\begin{tabular}{c@{\qquad}c}

\begin{tabular}{c|ccccccc}
\textbf{$M_2$}
& $y$ & $z$ & $u$ & $t$ & $w$ & $v$ & $q$\\ \hline
$y$ & .   & .   & .   & .   & $y$ & $y$ & $y$\\
$z$ & .   & $y$ & $y$ & $y$ & $z$ & $u$ & $t$\\
$u$ & .   & $y$ & $y$ & $y$ & $u$ & $t$ & $z$\\
$t$ & .   & $y$ & $y$ & $y$ & $t$ & $z$ & $u$\\
$w$ & $y$ & $z$ & $u$ & $t$ & $w$ & $v$ & $q$\\
$v$ & $y$ & $t$ & $z$ & $u$ & $v$ & $q$ & $w$\\
$q$ & $y$ & $u$ & $t$ & $z$ & $q$ & $w$ & $v$\\
\end{tabular}

&

\begin{tikzpicture}[
    scale=0.65,
    baseline=(current bounding box.center)
]

\draw[blue!55,line width=0.55pt]
    (0,-0.9)--(0,-1.5);

\draw[blue!55,line width=0.55pt]
    (0,-2.4)--(0,-3);

\draw[blue!55,line width=0.55pt]
    (0,-3.9)--(0,-4.5);

\draw (-1.7,-0.9) rectangle (1.7,0);
\node at (0,-0.45)
    {$w\,{\scriptstyle (=1)}\quad v\quad q$};

\draw (-1.7,-2.4) rectangle (1.7,-1.5);
\node at (0,-1.95)
    {$z\quad u\quad t$};

\draw (-0.7,-3.9) rectangle (0.7,-3);
\node at (0,-3.45) {$y$};

\draw (-0.7,-5.4) rectangle (0.7,-4.5);
\node at (0,-4.95) {$0$};

\end{tikzpicture}
\end{tabular}
\end{center}

The group of units is
\(G=\{w,v,q\}\cong C_3,\)
with identity $w$, and
\(N=\{0,y,z,u,t\}\)
is a nilpotent ideal satisfying
\(
N^2=\{0,y\}, N^3=\{0\}.
\)
The group action is noncentral. Indeed,
\(vz=t\neq u=zv.\)
The Green's $\mathcal{D}$-classes are
\(G, \{z,u,t\}, \{y\}, \{0\}.\)

The element $y$ is fixed by every unit,
whereas $z,u,t$ are cyclically permuted
by left multiplication by $v$.
Consequently,
\(I_\chi=\{0,y\}=N^2\)
for every nontrivial character
$\chi\in\widehat{G}$.
Since $N^2$ is an ideal of $M_2$,
$I_\chi$ is a two-sided ideal.

Since $N^2$ is an ideal of $M_2$,
$I_G$ is a two-sided ideal.

From the Cayley table, we see that
\[
Gy=yG=\{y\}
\]
and
\[
Gz=zG=Gu=uG=Gt=tG=\{z,u,t\}.
\]
Thus $Ga=aG$ for every $a\in M_2$,
and consequently
\[
GaGb=Gab \qquad (a,b\in M_2).
\]
\end{example}

For every Green's $\mathcal{D}$-class
$D\subseteq N$ and every $g\in G$, we have
\[
gD=D=Dg.
\]
Thus, the left and right actions of $G$
preserve each $\mathcal{D}$-class and induce
permutations of its elements. In particular,
every singleton $\mathcal{D}$-class is fixed
pointwise by $G$ on both sides.

In the preceding examples, we observed that every Green's
$\mathcal{D}$-class contained in $N$ is either
fixed pointwise by $G$ on both sides, or has
cardinality $|G|$, with both the left and
right actions of $G$ being regular.
Motivated by this observation, consider
the following conditions on every Green's
$\mathcal{D}$-class $D\subseteq N$:
\begin{enumerate}
\item $ga=a=ag$ for all $a\in D$ and $g\in G$;
\item $|D|=|G|$, and both the left and right
actions of $G$ on $D$ are regular.
\end{enumerate}

As we show below, if every $\mathcal{D}$-class
contained in $N$ satisfies at least one of
these conditions, then $Ga=aG$ for every
$a\in M$, and $I_\chi$ is a two-sided ideal
of $M$ for every $\chi\in\widehat{G}$.

\begin{prop}
Suppose that every Green's $\mathcal{D}$-class
$D\subseteq N$ satisfies at least one of the
two conditions above. Then
\[
Ga=aG \qquad \text{for every } a\in M.
\]
Moreover, $I_{1_G}=\emptyset$, and for every
nontrivial character $\chi\in\widehat{G}$,
the set $I_\chi$ is a proper two-sided ideal
of $M$, independent of the choice of $\chi$.
\end{prop}

\begin{proof}
Let $x\in M$.
If $x\in G$, then $Gx=xG=G$.
If $x\in N$, the hypothesis implies
that either $Gx=xG=\{x\}$ or
$Gx=xG=D$, where $D$ is the
$\mathcal{D}$-class containing $x$.
Thus
\[
Gx=xG \qquad (x\in M).
\]

Clearly, $I_{1_G}=\emptyset$.
Let $\chi\ne1_G$.

If $a\in G$, then $G_a=\{1\}
\subseteq\ker\chi$, so $a\notin I_\chi$.

Now let $a\in N$. By hypothesis, there
are two possibilities. If the
$\mathcal{D}$-class containing $a$ is
fixed pointwise by $G$, then $G_a=G$.
Since $\chi$ is nontrivial, we have
$G_a\not\subseteq\ker\chi$, and hence
$a\in I_\chi$.

Otherwise, both actions of $G$ on the
$\mathcal{D}$-class containing $a$ are
regular. Thus $G_a=\{1\}\subseteq
\ker\chi$, so $a\notin I_\chi$.

Consequently,
\[
I_\chi=\{a\in N:ga=a
\text{ for every }g\in G\}.
\]
In particular, $I_\chi$ is independent
of the choice of nontrivial character.

Since $z\in I_\chi$, the set $I_\chi$
is nonempty.

Let $a\in I_\chi$ and $x\in M$.
Since $Gx=xG$, for every $g\in G$
there exists $h\in G$ such that
$gx=xh$.
Hence
\[
g(xa)=(gx)a=(xh)a=x(ha)=xa.
\]
Moreover,
\[
g(ax)=(ga)x=ax.
\]
Since $N$ is an ideal of $M$, we have
$xa,ax\in N$, and consequently
$xa,ax\in I_\chi$.

Thus $I_\chi$ is a two-sided ideal.
Finally, $I_\chi$ is proper since
$I_\chi\cap G=\emptyset$.
\end{proof}

For commutative monoids, $I_\chi$ is an ideal
of $M$ for every nontrivial character
$\chi\in\widehat{G}$.
However, for noncommutative monoids with
central idempotents, it is not clear whether
this property follows from the Frobenius
property of $\mathbb{C}_0M$. This motivates
the following open problem.

\begin{problem}
Does there exist a finite monoid with zero
$M=G\sqcup N$, where $G$ is an abelian group
of units, $N$ is a nilpotent ideal, and all
idempotents of $M$ are central, such that
$\mathbb{C}_0M$ is Frobenius, but $I_\chi$
is not an ideal of $M$ for some nontrivial
character $\chi\in\widehat{G}$?
\end{problem}

In the following subsection, we investigate
the relationship between the Frobenius
property of $\mathbb{C}_0M$ and the
two-sided ideal property of $I_\chi$.
Although the general question remains open,
we establish several structural results
and obtain partial answers in the particular
cases where $G$ is a cyclic group of
order $2$ or $4$.

In the next section, rather than imposing
the above conditions on Green's
$\mathcal{D}$-classes, we assume only that
multiplication on $M/G$ is well-defined
and that $I_\chi$ is a two-sided ideal
of $M$ for every nontrivial character
$\chi\in\widehat{G}$.


\subsection{The Frobenius Property and the Ideals $I_\chi$}
\label{FrobeniusNecessaryConditions}

Motivated by the open problem formulated
in the preceding subsection, we now
investigate the relationship between
the Frobenius property of $A$ and
the ideal property of $I_\chi$.
We establish several necessary conditions
for $A$ to be Frobenius and obtain
partial answers to the open problem
in the particular cases where $G$
is a cyclic group of order $2$ or $4$.

Throughout this subsection, we retain the
assumption made at the beginning of the
section that $G$ is abelian, although some
of the results remain valid without this
assumption. However, we do not assume that
\[
GaGb=Gab \qquad (a,b\in M)
\]
or that $I_\chi$ is a two-sided ideal of $M$
for every nontrivial character
$\chi\in\widehat{G}$, unless otherwise stated.

In particular, we examine the relationship
between the annihilating elements of $N$,
their $G$-orbits, and the stabilizers
of the nonzero elements of $M$.

Since $A$ is Frobenius, we have
\[
\operatorname{Ann}_r(J)
\cong (A/J)^*
\cong (\mathbb{C}G)^*
\cong \mathbb{C}G
\]
as left $\mathbb{C}G$-modules, where
the last isomorphism follows from
the fact that $\mathbb{C}G$ is a
symmetric algebra.
Dually, we have
\[
\operatorname{Ann}_{\ell}(J)
\cong (A/J)^*
\cong (\mathbb{C}G)^*
\cong \mathbb{C}G
\]
as right $\mathbb{C}G$-modules.
In particular,
\[
\dim_{\mathbb{C}}\operatorname{Ann}_r(J)
=
\dim_{\mathbb{C}}\operatorname{Ann}_{\ell}(J)
=
|G|.
\]
Moreover, since every finite-dimensional
Frobenius algebra is quasi-Frobenius,
its left and right socles coincide
(see \cite[Theorem~3.4]{NicholsonYousif2003}).
Since
\[
\operatorname{Soc}({}_AA)
=
\operatorname{Ann}_r(J)
\quad\text{and}\quad
\operatorname{Soc}(A_A)
=
\operatorname{Ann}_{\ell}(J),
\]
we obtain
\[
\operatorname{Ann}_r(J)
=
\operatorname{Ann}_{\ell}(J).
\]
%
%
%
%

Before proceeding further, we establish
a general property of $\operatorname{Ann}_\ell(J)$
that holds without assuming that $A$ is
Frobenius, that $G$ is abelian, or that
multiplication on $M/G$ is well-defined.

\begin{lem}\label{lem:irreducible-annihilator}
Every irreducible left $\mathbb{C}G$-module
is isomorphic to a left $\mathbb{C}G$-submodule
of $\operatorname{Ann}_\ell(J)$.

In particular, if $G$ is nontrivial, then
there exist $h\in G$, a nonzero element
$w\in\operatorname{Ann}_\ell(J)$, and
$\lambda\in\mathbb{C}\setminus\{1\}$
such that
\(hw=\lambda w.\)

Furthermore, if $G=\{1,g\}$ with $g^2=1$,
then there exists a nonzero element
$w\in\operatorname{Ann}_\ell(J)$ such that
\(gw=-w.\)
If, in addition, $A$ is Frobenius, then
\[
\dim_{\mathbb{C}}
\{u\in\operatorname{Ann}_r(J):gu=-u\}=1.
\]
\end{lem}

\begin{proof}
Since $\mathbb{C}G$ is semisimple, every
irreducible left $\mathbb{C}G$-module
is isomorphic to a submodule of the
regular left $\mathbb{C}G$-module.

Let $V$ be an arbitrary irreducible left
$\mathbb{C}G$-submodule of $\mathbb{C}G$.
Since $\mathbb{C}G\subseteq A$ and $J$
is nilpotent, there exists a maximal
integer $k\geq 0$ such that
\(VJ^k\neq 0,\)
where $J^0=A$.
Choose $v\in V$ and $y\in J^k$ such that
\(w=vy\neq0,\)
where $J^0=A$.
By maximality of $k$, we have
\(VJ^{k+1}=0.\)
Consequently,
\(wJ=0,\)
so
\(w\in\operatorname{Ann}_\ell(J).\)

Moreover, the map
\[
\varphi:V\longrightarrow
\operatorname{Ann}_\ell(J),
\qquad
u\longmapsto uy,
\]
is a homomorphism of left
$\mathbb{C}G$-modules.
Since $\varphi(v)=w\neq0$ and
$V$ is irreducible, $\varphi$ is injective.
Thus $\varphi(V)$ is a nontrivial
irreducible $\mathbb{C}G$-submodule of
$\operatorname{Ann}_\ell(J)$. 
This proves the first assertion.

We now prove the second assertion.
Since $G$ is nontrivial, the regular
left $\mathbb{C}G$-module contains a
nontrivial irreducible submodule.
By the first assertion, there exists
a nontrivial irreducible left
$\mathbb{C}G$-submodule $U$ of
$\operatorname{Ann}_\ell(J)$.

Since $U$ is nontrivial, there exists
$h\in G$ such that the linear transformation
\[
T_h:U\longrightarrow U,
\qquad u\longmapsto hu,
\]
is not the identity.

Let $r$ be the order of $h$.
Since $h^r=1$, we have
\(T_h^r=\operatorname{id}_U.\)
Hence the minimal polynomial of $T_h$
divides $X^r-1$.
Since $X^r-1$ has no repeated roots
over $\mathbb{C}$, the transformation
$T_h$ is diagonalizable.
Since $T_h$ is not the identity,
it has an eigenvalue
$\lambda\in\mathbb{C}\setminus\{1\}$.
Consequently, there exists a nonzero
element $w\in U$ such that
\[
hw=T_h(w)=\lambda w.
\]
Since $U\subseteq\operatorname{Ann}_\ell(J)$,
this proves the second assertion.

Finally, if $G=\{1,g\}\cong C_2$, then
necessarily $h=g$. Since $g^2=1$,
we have
\(w=g^2w=\lambda^2w.\)
Since $w\neq0$ and $\lambda\neq1$,
we obtain $\lambda=-1$, and hence
\(gw=-w.\)

Suppose, in addition, that $A$ is Frobenius.
Then, as left $\mathbb{C}G$-modules, we have
\(\operatorname{Ann}_r(J)\cong\mathbb{C}G.\)
Now
\[
\mathbb{C}G
=
\mathbb{C}e_+\oplus\mathbb{C}e_-,
\qquad
e_\pm=\frac{1\pm g}{2}.
\]
Since
\(ge_+=e_+\) and \(ge_-=-e_-\),
the eigenspace corresponding to the
eigenvalue $-1$ in the regular left
$\mathbb{C}G$-module has dimension one.
Consequently,
\[
\dim_{\mathbb{C}}
\{u\in\operatorname{Ann}_r(J):gu=-u\}=1.
\]
\end{proof}

Suppose that $N\neq\{z\}$.
Since $N$ is nilpotent, there exists
an integer $r\geq 1$ such that
\[
N^r\neq\{z\}
\quad\text{and}\quad
N^{r+1}=\{z\}.
\]
For any $b\in N^r\setminus\{z\}$, we have
\[
Nb=bN=\{z\}.
\]
Consequently,
\[
\operatorname{Ann}_r(J)\cap
\operatorname{Ann}_{\ell}(J)\cap
(N\setminus\{z\})\neq\emptyset.
\]
We call any element $b\in N\setminus\{z\}$
satisfying $Nb=bN=\{z\}$ an
\emph{annihilating element} of $N$.

In the following lemmas, we investigate
the relationship between the annihilating
elements of $N$, their $G$-orbits, and
the stabilizers of the nonzero elements
of $M$.

We first show that if $A$ is Frobenius,
then all nonzero elements of $N$
annihilated on the left by $N$ belong to
a single left $G$-orbit. Dually, all nonzero
elements of $N$ annihilated on the right
by $N$ belong to a single right $G$-orbit.

Using this result, we show that every
nonzero annihilating element of $N$ is
both a left and a right multiple of
every nonzero element of $M$.
These results enable us to establish
a sufficient condition under which
$I_\chi=\{z\}$ for every nontrivial
character $\chi\in\widehat{G}$, and
hence $I_\chi$ is a two-sided ideal
of $M$.

\begin{lem}\label{lem:unique-annihilating-orbit}
Suppose that $A$ is Frobenius.
If $b,c\in N\setminus\{z\}$ satisfy
\(Nb=Nc=\{z\},\)
then $Gb=Gc$.

Dually, if
\(bN=cN=\{z\},\)
then $bG=cG$.
\end{lem}

\begin{proof}
Since $A$ is Frobenius, we have
\(\operatorname{Ann}_r(J)\cong\mathbb{C}G\)
as left $\mathbb{C}G$-modules.

For a left $\mathbb{C}G$-module $V$, let
\[
V^G=\{v\in V:gv=v\text{ for every }g\in G\}
\]
denote the subspace of $G$-invariant elements.
The above isomorphism induces an isomorphism
\[
\operatorname{Ann}_r(J)^G
\cong(\mathbb{C}G)^G.
\]

We claim that
\[
(\mathbb{C}G)^G
=
\mathbb{C}\left(\sum_{g\in G}g\right).
\]
Indeed, let
\[
a=\sum_{g\in G}\alpha_g g
\in(\mathbb{C}G)^G.
\]
Then, for every $h\in G$, we have
\[
\sum_{g\in G}\alpha_g g
=a=ha
=\sum_{g\in G}\alpha_g hg
=\sum_{g\in G}\alpha_{h^{-1}g}g.
\]
Comparing coefficients, we obtain
\(\alpha_g=\alpha_{h^{-1}g}\) for \(g,h\in G\).
Taking $h=g$, we obtain $\alpha_g=\alpha_1$
for every $g\in G$. Hence
\[
a=\alpha_1\sum_{g\in G}g.
\]
Conversely, since left multiplication by
any $h\in G$ permutes the elements of $G$,
we have
\[
h\left(\sum_{g\in G}g\right)
=\sum_{g\in G}hg
=\sum_{g\in G}g.
\]
This proves the claim. Consequently,
\[
\dim_{\mathbb{C}}\operatorname{Ann}_r(J)^G
=\dim_{\mathbb{C}}(\mathbb{C}G)^G=1.
\]

Now suppose that $Gb\neq Gc$.
Since $N$ is an ideal of $M$ and
$Nb=Nc=\{z\}$, we have
\[
N(Gb)=(NG)b=Nb=\{z\}
\]
and, similarly, $N(Gc)=\{z\}$.
Consequently,
\[
\mathbb{C}(Gb)\oplus\mathbb{C}(Gc)
\subseteq\operatorname{Ann}_r(J).
\]

Consider the orbit sums
\[
v_b=\sum_{u\in Gb}u,
\qquad
v_c=\sum_{v\in Gc}v.
\]
Since left multiplication by any element
of $G$ permutes the elements of each orbit,
both $v_b$ and $v_c$ belong to
$\operatorname{Ann}_r(J)^G$.
Moreover, they are nonzero and linearly
independent, since $Gb$ and $Gc$ are
disjoint subsets of the monoid basis of $A$.
It follows that
\[
\dim_{\mathbb{C}}\operatorname{Ann}_r(J)^G
\geq 2,
\]
a contradiction. Therefore $Gb=Gc$.

The second assertion follows by duality.
\end{proof}

As a consequence of the preceding lemma,
we show that every nonzero element of $M$
has any nonzero annihilating element of $N$
as both a left and a right multiple.

\begin{lem}\label{lem:right-multiple-annihilating-orbit}
Suppose that $A$ is Frobenius.
Then, for every annihilating element
$b\in N\setminus\{z\}$ and every
$m\in M\setminus\{z\}$, we have
\[
b\in mM\cap Mm.
\]
Equivalently, there exist $c,d\in M$
such that
\(mc=b=dm.\)
\end{lem}

\begin{proof}
Let $m\in M\setminus\{z\}$.
If $m\in G$, taking $c=m^{-1}b$ gives
$mc=b$.

Suppose that $m\in N\setminus\{z\}$.
Since $N$ is nilpotent, there exists
a largest integer $r\geq 0$ such that
\(mN^r\neq\{z\},\)
where $N^0=\{1\}$.

Choose $c'\in N^r$ such that $mc'\neq z$.
By maximality of $r$, we have
\[
(mc')N=\{z\}.
\]
Since $bN=\{z\}$, the dual assertion of
Lemma~\ref{lem:unique-annihilating-orbit}
implies that
\((mc')G=bG.\)
In particular, there exists $g\in G$
such that $mc'=bg$.
Taking $c=c'g^{-1}$, we obtain
\[
mc=mc'g^{-1}=bgg^{-1}=b.
\]

The existence of $d\in M$ such that
$dm=b$ follows by duality.
Consequently,
\[
b\in mM\cap Mm.
\]
\end{proof}

\begin{lem}\label{lem:trivial-stabilizers}
Suppose that there exists
$b\in M\setminus\{z\}$ such that
$G_b=\{1\}$ and, for every
$m\in M\setminus\{z\}$, there exists
$c\in M$ satisfying $mc=b$.

Then
\(G_m=\{1\}\)
for every \(m\in M\setminus\{z\}\).
In particular, for every nontrivial
character $\chi\in\widehat{G}$, we have
\(I_\chi=\{z\},\)
and hence $I_\chi$ is a two-sided ideal
of $M$.
\end{lem}

\begin{proof}
Let $m\in M\setminus\{z\}$ and $g\in G_m$.
By hypothesis, there exists $c\in M$
such that $mc=b$.
Since $gm=m$, we have
\[
gb=g(mc)=(gm)c=mc=b.
\]
Thus $g\in G_b=\{1\}$, and hence $g=1$.
Therefore
\(G_m=\{1\}\)
for every \(m\in M\setminus\{z\}\).

Now let $\chi\in\widehat{G}$ be a
nontrivial character.
Since
\[
G_m=\{1\}\subseteq\ker\chi
\qquad (m\in M\setminus\{z\}),
\]
we have $I_\chi\subseteq\{z\}$.
On the other hand, since $G_z=G$ and
$\chi$ is nontrivial, we have
$z\in I_\chi$.

Consequently, $I_\chi=\{z\}$, which
is a two-sided ideal of $M$.
\end{proof}

Combining the preceding two lemmas, we obtain
a sufficient condition under which $I_\chi$
is a two-sided ideal of $M$ for every
nontrivial character $\chi\in\widehat{G}$,
provided that $A$ is Frobenius.

\begin{cor}\label{cor:frobenius-trivial-stabilizers}
Suppose that $A$ is Frobenius and that
there exists an annihilating element
$b\in N\setminus\{z\}$ such that
$G_b=\{1\}$.
Then, for every nontrivial character
$\chi\in\widehat{G}$, we have
$I_\chi=\{z\}$, and hence $I_\chi$
is a two-sided ideal of $M$.
\end{cor}

\begin{proof}
By Lemma~\ref{lem:right-multiple-annihilating-orbit},
we have $b\in mM$ for every
$m\in M\setminus\{z\}$.
Since $G_b=\{1\}$, the result follows from
Lemma~\ref{lem:trivial-stabilizers}.
\end{proof}

We now turn our attention to the case
where the stabilizer $G_b$ of a nonzero
annihilating element $b$ of $N$ is
nontrivial. The following lemma provides
a necessary condition for $I_\chi$ not
to be a left ideal of $M$.

\begin{lem}\label{lem:nonfree-annihilating-orbit}
Let $b\in N\setminus\{z\}$ be an
annihilating element. Suppose that
\[
Gb\cap mM\neq\emptyset
\qquad (m\in M\setminus\{z\}).
\]
Then
\[
G_m\subseteq G_b
\qquad (m\in M\setminus\{z\}).
\]
In particular, if $I_\chi$ is not a
left ideal of $M$ for some nontrivial
character $\chi\in\widehat{G}$, then
\(|Gb|<|G|.\)
\end{lem}

\begin{proof}
Let $m\in M\setminus\{z\}$ and $g\in G_m$.
By hypothesis, there exist $c\in M$ and
$h\in G$ such that $mc=hb$.
Since $gm=m$, we have
\[
ghb=g(mc)=(gm)c=mc=hb.
\]
Since $G$ is abelian, it follows that
$gb=b$. Thus $g\in G_b$, and hence
\(G_m\subseteq G_b.\)

Now suppose that $I_\chi$ is not a left
ideal for some nontrivial character
$\chi\in\widehat{G}$.
Since $\{z\}$ is a two-sided ideal,
there exists $m\in I_\chi\setminus\{z\}$.
Consequently,
\(G_m\not\subseteq\ker\chi.\)
Since $G_m\subseteq G_b$, we obtain
\(G_b\not\subseteq\ker\chi.\)
In particular, $G_b\neq\{1\}$.
By the orbit--stabilizer theorem,
\[
|Gb|=\frac{|G|}{|G_b|}<|G|.
\]
\end{proof}

We now investigate the structure of
$\operatorname{Ann}_r(J)$ in the case
where $A$ is Frobenius, but $I_\chi$
is not a two-sided ideal of $M$ for
some nontrivial character
$\chi\in\widehat{G}$.

\begin{prop}\label{prop:annihilator-support}
Suppose that $A$ is Frobenius
and that $I_\chi$ is not a two-sided
ideal of $M$ for some nontrivial
character $\chi\in\widehat{G}$.
Let $b\in N\setminus\{z\}$ be an
annihilating element.

Then there exists a nonzero element
\[
v=\sum_{i=1}^{s}\alpha_i a_i
\in\operatorname{Ann}_r(J),
\]
where $s\geq 2$,
$\alpha_i\in\mathbb{C}\setminus\{0\}$,
and $a_1,\ldots,a_s$ are pairwise
distinct elements of
$M\setminus(Gb\cup\{z\})$.

Moreover, for every $n\in N$ and every
$i\in\{1,\ldots,s\}$ such that
$na_i\neq z$, there exists $j\neq i$
such that
\(na_j=na_i.\)
\end{prop}

\begin{proof}
By Lemma~\ref{lem:right-multiple-annihilating-orbit},
we have
\[
b\in mM
\qquad (m\in M\setminus\{z\}).
\]
In particular,
\[
Gb\cap mM\neq\emptyset
\qquad (m\in M\setminus\{z\}).
\]

Since $I_\chi$ is  a right ideal
of $M$, our assumption
implies that $I_\chi$ is not a left
ideal of $M$.
Consequently, by
Lemma~\ref{lem:nonfree-annihilating-orbit},
we have
\(|Gb|<|G|.\)

Since
\[
\mathbb{C}(Gb)\subseteq\operatorname{Ann}_r(J)
\quad\text{and}\quad
\dim_{\mathbb{C}}\operatorname{Ann}_r(J)=|G|,
\]
we obtain
\(\mathbb{C}(Gb)\subsetneq\operatorname{Ann}_r(J).\)

By choosing an element of
$\operatorname{Ann}_r(J)\setminus\mathbb{C}(Gb)$
and subtracting its terms supported on $Gb$,
we obtain a nonzero element
\(v\in\operatorname{Ann}_r(J)\)
whose support is disjoint from $Gb$.

Write
\[
v=\sum_{i=1}^{s}\alpha_i a_i,
\]
where
\(\alpha_i\in\mathbb{C}\setminus\{0\}\),
\(a_i\in M\setminus(Gb\cup\{z\})\),
and the elements $a_1,\ldots,a_s$ are
pairwise distinct.

We claim that $s\geq 2$.
Indeed, if $s=1$, then
\(v=\alpha_1a_1.\)
Since $v\in\operatorname{Ann}_r(J)$,
we obtain
\(Na_1=\{z\}.\)
In particular, $a_1\notin G$, since
$N\setminus\{z\}\neq\emptyset$.
Thus $a_1\in N\setminus\{z\}$.
By Lemma~\ref{lem:unique-annihilating-orbit},
we have $Ga_1=Gb$, and hence $a_1\in Gb$,
a contradiction.

Now, for every $n\in N$, we have
\[
nv=\sum_{i=1}^{s}\alpha_i(na_i)=0
\]
in $\mathbb{C}_0M$.

Since all the coefficients $\alpha_i$
are nonzero, for every $n\in N$ and every
$i\in\{1,\ldots,s\}$ such that $na_i\neq z$,
there exists $j\neq i$ satisfying
\(na_j=na_i.\)
Otherwise, the coefficient of $na_i$
in $nv$ would be $\alpha_i\neq 0$,
a contradiction.
\end{proof}


The condition $|Gb|<|G|$ obtained in
Lemma~\ref{lem:nonfree-annihilating-orbit}
is necessary but not sufficient for
$I_\chi$ to fail to be a two-sided ideal
of $M$ for some nontrivial character
$\chi\in\widehat{G}$, as the following
example demonstrates.
Indeed, the following example shows that
$A$ can be Frobenius and $|Gb|<|G|$ for
a nonzero annihilating element $b$ of $N$,
while $I_\chi$ is a two-sided ideal of $M$
for every nontrivial character
$\chi\in\widehat{G}$.

\begin{example}
Let
\(G=\{1,w\}, w^2=1,\)
and let
\(N=\{z,b,c,d\},\)
where $z$ is a zero element.
Define multiplication on $N$ by the following
Cayley table:
\[
\begin{array}{c|ccc}
  & b & c & d\\
\hline
b & \cdot & \cdot & \cdot\\
c & \cdot & b & b\\
d & \cdot & b & b
\end{array}
\]

In particular, we have
\(N^2=\{z,b\}\)
and \(N^3=\{z\}.\)
Thus $N$ is a nilpotent semigroup of
nilpotency index $3$.
Now put $M=G\sqcup N$ and define the
multiplication involving $w$ and the
elements of $N$ by
\[
\begin{aligned}
wb&=bw=b,\\
wc&=cw=d,\\
wd&=dw=c,\\
wz&=zw=z.
\end{aligned}
\]
Together with the multiplication in $G$
and $N$, these rules give the following
Cayley table:
\begin{center}
\begin{tabular}{cc}
\begin{tabular}{c}
$\begin{array}{c|ccccc}
  & 1 & w & b & c & d\\
\hline
1 & 1 & w & b & c & d\\
w & w & 1 & b & d & c\\
b & b & b & \cdot & \cdot & \cdot\\
c & c & d & \cdot & b & b\\
d & d & c & \cdot & b & b
\end{array}$
\end{tabular}
&
\begin{tabular}{c}
\begin{tikzpicture}[x=1cm,y=1cm]
\draw[blue!55,line width=0.55pt]
(0,-0.7)--(0,-1.3);
\draw[blue!55,line width=0.55pt]
(0,-2)--(0,-2.6);
\draw[blue!55,line width=0.55pt]
(0,-3.3)--(0,-3.9);

\draw[line width=0.45pt]
(-1,-0.7) rectangle (1,0);
\node at (0,-0.35) {${}^*1\qquad w$};

\draw[line width=0.45pt]
(-1,-2) rectangle (1,-1.3);
\node at (0,-1.65) {$c\qquad d$};

\draw[line width=0.45pt]
(-0.65,-3.3) rectangle (0.65,-2.6);
\node at (0,-2.95) {$b$};

\draw[line width=0.45pt]
(-0.65,-4.6) rectangle (0.65,-3.9);
\node at (0,-4.25) {${}^*z$};
\end{tikzpicture}
\end{tabular}
\end{tabular}
\end{center}

Thus $M$ is a finite commutative monoid
with zero $z$, group of units $G$, and
nilpotent ideal $N$.
In particular, multiplication on $M/G$
is well-defined, and $I_\chi$ is a
two-sided ideal of $M$ for every
nontrivial character $\chi\in\widehat{G}$.

Since
\(Nb=bN=\{z\},\)
the element $b$ is a nonzero two-sided
annihilating element of $N$.
On the other hand,
\(wb=b.\)
Therefore,
\[
G_b=\{g\in G:gb=b\}=G.
\]
In particular,
\(|Gb|=1<2=|G|.\)
Thus the action of $G$ on the annihilating orbit
$Gb$ is not free.

Consider
\[
v=\lambda 1+\mu w+\alpha b+\beta c+\gamma d
\in A.
\]
From the Cayley table, we have
\[
\begin{aligned}
bv&=(\lambda+\mu)b,\\
cv&=\lambda c+\mu d+(\beta+\gamma)b,\\
dv&=\lambda d+\mu c+(\beta+\gamma)b.
\end{aligned}
\]
Hence
\[
Jv=0
\quad\Longleftrightarrow\quad
\lambda=\mu=0
\quad\text{and}\quad
\beta+\gamma=0.
\]
Consequently,
\[
\operatorname{Ann}_r(J)
=\mathbb{C}b\oplus\mathbb{C}(c-d).
\]

In particular,
\(\dim_{\mathbb{C}}\operatorname{Ann}_r(J)=2=|G|.\)
Moreover,
\(
\mathbb{C}(Gb)=\mathbb{C}b
\subsetneq\operatorname{Ann}_r(J).
\)
The additional annihilator element is
\(
c-d\in\operatorname{Ann}_r(J),
\)
although neither $c$ nor $d$ belongs to
$\operatorname{Ann}_r(J)$.

The contracted semigroup determinant of $M$
is nonzero, and hence $A$
is a Frobenius algebra.
\end{example}

We now consider the particular case where
$G$ is a cyclic group of order $4$.
Under the additional assumptions that
multiplication on $M/G$ is well-defined
and that $A$ is Frobenius, we establish
a sufficient condition for $I_\chi$ to be
a two-sided ideal of $M$ for every
faithful character $\chi\in\widehat{G}$.

\begin{prop}\label{prop:C4-stabilizer-symmetry}
Suppose that $G=\langle w\rangle\cong C_4$,
multiplication on $M/G$ is well-defined,
and $A$ is Frobenius.

Let $b\in N\setminus\{z\}$ be an
annihilating element such that
\(G_b=\langle w^2\rangle.\)
Then, for every $a\in M$, we have
\[
aw^2=a\quad\Longrightarrow\quad w^2a=a.
\]
\end{prop}

\begin{proof}
Since $A$ is Frobenius,
$\operatorname{Ann}_r(J)$ is isomorphic
to the regular right $\mathbb{C}G$-module.
Since $Nb=\{z\}$ and
$G_b=\langle w^2\rangle$, we have
\[
\mathbb{C}\{b,wb\}
\subseteq\operatorname{Ann}_r(J).
\]

Moreover, the orbit condition implies that
right multiplication by $w$ permutes the
two elements of $Gb=\{b,wb\}$.
Consequently, right multiplication by
$w^2$ fixes both elements of $Gb$.
Hence
\[
\mathbb{C}\{b,wb\}
\subseteq
\{s\in\operatorname{Ann}_r(J):sw^2=s\}.
\]

On the other hand, in the regular right
$\mathbb{C}G$-module, we have
\[
\{u\in\mathbb{C}G:uw^2=u\}
=
\mathbb{C}(1+w^2)\oplus
\mathbb{C}(w+w^3).
\]
Therefore,
\[
\dim_{\mathbb{C}}
\{s\in\operatorname{Ann}_r(J):sw^2=s\}
=2.
\]
Since $\mathbb{C}\{b,wb\}$ also has
dimension two, we obtain
\begin{equation}
\label{eq:right-fixed-socle}
\{s\in\operatorname{Ann}_r(J):sw^2=s\}
=\mathbb{C}\{b,wb\}.
\end{equation}

Let $r$ be such that
\(N^r=\{z\}.\)
We prove the assertion by descending induction
on the powers of $N$.

The assertion is immediate for $N^r$.

Suppose that, for every $c\in N^{k+1}$,
\[
cw^2=c\quad\Longrightarrow\quad w^2c=c.
\]
Take $a\in N^k$ satisfying
\(
aw^2=a.
\)
For every $d\in N$, we have
\(
(da)w^2=da.
\)
Since $da\in N^{k+1}$, the induction hypothesis
implies
\begin{equation}
\label{eq:fixed-next-layer}
w^2(da)=da.
\end{equation}
Since multiplication on $M/G$ is
well-defined, by
Proposition~\ref{prop:quotient-well-defined},
we have $Gdw=Gd$.
In particular, $dw\in Gd$.
Since $G=\langle w\rangle$, there exists
an integer $t_d$ such that
\(dw=w^{t_d}d.\)
Consequently,
\[
dw^2=(dw)w=w^{t_d}(dw)=w^{2t_d}d.
\]
Therefore,
\[
d(a-w^2a)
=da-(dw^2)a
=da-w^{2t_d}(da)
=0,\]
where the last equality follows from
\eqref{eq:fixed-next-layer}.
Hence
\(
u=a-w^2a\in \operatorname{Ann}_r(J).
\)

On the other hand, since $aw^2=a$, we have $uw^2=u$.
Thus, by \eqref{eq:right-fixed-socle},
\(u\in\mathbb CB.\)
But
\[
w^2u
=w^2a-w^4a
=w^2a-a
=-u.
\]
Since $w^2$ fixes every element of $B$, it
also fixes $u$. Consequently,
\(u=-u.\)
As the characteristic is zero, $u=0$.
Therefore,
\(w^2a=a.\)

This completes the descending induction and
proves the assertion for every $a\in N$.

For $a\in G$, the implication is immediate,
since $aw^2\neq a$.
\end{proof}
  
As a consequence of the preceding proposition,
we obtain the following corollary.

\begin{cor}
Suppose that $G=\langle w\rangle\cong C_4$,
multiplication on $M/G$ is well-defined,
and $A$ is Frobenius.
If there exists an annihilating element
$b\in N\setminus\{z\}$ such that
$G_b=\langle w^2\rangle$, then
$I_\chi$ is a two-sided ideal of $M$
for every faithful character
$\chi\in\widehat{G}$.
\end{cor}

\begin{proof}
Since $\chi$ is faithful, we have
$\ker\chi=\{1\}$.
Moreover, every nontrivial subgroup of
$G=\langle w\rangle\cong C_4$ contains
$w^2$. Hence, for every $a\in M$,
\[
\begin{aligned}
a\in I_\chi
&\Longleftrightarrow G_a\not\subseteq\ker\chi\\
&\Longleftrightarrow G_a\neq\{1\}\\
&\Longleftrightarrow w^2\in G_a\\
&\Longleftrightarrow w^2a=a.
\end{aligned}
\]
By Proposition~\ref{prop:C4-stabilizer-symmetry},
\[
aw^2=a\quad\Longrightarrow\quad w^2a=a.
\]

Conversely, suppose $w^2a=a$.
Then, there exists an
integer $t$ such that
\(aw=w^ta.\)
Consequently,
\(aw^2=w^{2t}a=a,\)
because $w^2a=a$.

Therefore,
\begin{equation}
\label{eq:equivalent-fixedness}
w^2a=a
\quad\Longleftrightarrow\quad
aw^2=a.
\end{equation}

Now take $x\in I_\chi$ and $a\in M$.
By \eqref{eq:equivalent-fixedness},
\(xw^2=x.\)
Thus
\((ax)w^2=ax.\)
Applying \eqref{eq:equivalent-fixedness}
again gives
\(w^2(ax)=ax.\)
Hence
\(ax\in I_\chi,\)
and therefore
\(MI_\chi\subseteq I_\chi.\)

Furthermore, if $x\in I_\chi$, then
\(w^2(xa)=xa.\)
Thus
\(xa\in I_\chi,\)
which proves
\(I_\chi M\subseteq I_\chi.\)

Consequently, $I_\chi$ is a two-sided
ideal of $M$.
\end{proof}

We now investigate the relationship between
the nilpotency index of $N$ and the ideal
property of $I_\chi$.
In the particular case where $G$ is a cyclic
group of order $2$, we show that if the
nilpotency index of $N$ is at most $3$,
then the Frobenius property of $A$ implies
that $I_\chi$ is a two-sided ideal of $M$.

\begin{prop}
Suppose that $G=\{1,g\}\cong C_2$ and
$N^3=\{z\}$.
Let $\chi$ be the unique nontrivial
character of $G$.
If $I_\chi$ is not a left ideal of $M$,
then $A$ is not Frobenius.
\end{prop}

\begin{proof}
Since $I_\chi$ is not a left ideal, there exist
$a,x\in N$ such that
\(ga=a\) and \(g(xa)\neq xa.\)
Put
\(b=xa\) and \(c=gb=(gx)a.\)
Then
\(b,c\in N^2\setminus\{z\}\) and \(b\neq c\).

Since $N^3=\{z\}$, we have
\(Nb=Nc=\{z\}.\)
Consequently,
\(b,c\in T,\)
where
\[
T=\{t\in N:Nt=\{z\}\}.
\]

Suppose, towards a contradiction, that $A$ is
Frobenius. Since
\(A/J\cong\mathbb CG,\)
we have
\(\dim_{\mathbb C}\operatorname{Ann}_r(J)=2.\)
As $b$ and $c$ are distinct semigroup elements
belonging to $\operatorname{Ann}_r(J)$, they are
linearly independent. Hence
\[
\operatorname{Ann}_r(J)
=\mathbb Cb\oplus\mathbb Cc.
\]

Every element of $T\setminus\{z\}$ belongs to
$\operatorname{Ann}_r(J)$. Therefore,
\(T=\{z,b,c\}.\)
Since $gb=c$ and $gc=b$, it follows that
$T=\{z\}\sqcup Gb$ and $|Gb|=|G|=2$.
By the orbit--stabilizer theorem, we have
$G_b=\{1\}$.

By Lemma~\ref{lem:right-multiple-annihilating-orbit},
we have $b\in mM$ for every
$m\in M\setminus\{z\}$.
Consequently, by
Lemma~\ref{lem:trivial-stabilizers},
we have
\[
G_m=\{1\}
\qquad(m\in M\setminus\{z\}).
\]
In particular, $ga\neq a$, contrary to
our assumption.
\end{proof}

Consequently, any counterexample to the
open problem formulated above with
$G\cong C_2$ must satisfy
$N^3\neq\{z\}$.
In other words, the nilpotency index
of $N$ must be at least $4$.


\section{Determinants of a Class of Finite Semigroups with Central Idempotents}
\label{CentralIdempotentDeterminant}

We now continue our discussion of Section~6
of Steinberg's paper, whose initial results
were recalled in
Subsection~\ref{SemAlgebraCentralIdem},
and extend his determinant computation
for commutative semigroups to a class of
finite semigroups with central idempotents
satisfying the structural conditions
discussed in Section~\ref{OrbitFrobenius}.
We then apply our results to compute
explicitly the contracted semigroup
determinants of the two Frobenius monoids
presented in
Subsection~\ref{CharacterIdeals}.

We retain the notation and setting of
Section~\ref{OrbitFrobenius}.
Thus, $M=G\sqcup N$ is a finite monoid
with zero $z$, group of units $G$,
and nilpotent ideal $N$.
Throughout this section, we assume that
$G$ is abelian, multiplication on $M/G$
is well-defined, and $I_\chi$ is a
two-sided ideal of $M$ for every
nontrivial character $\chi\in\widehat{G}$.

Recall from Section~\ref{OrbitFrobenius}
that $m_1,\ldots,m_r$, with $m_1=1$,
are the fixed representatives of the
$G$-orbits on $M\setminus\{z\}$ and that
$G_i=G_{m_i}$ for each $i$.
Moreover, whenever $m_im_j\neq z$,
the index $f(i,j)$ is determined by
\[
m_im_j\in Gm_{f(i,j)}.
\]

Define
\[
M_{\chi} =
\begin{cases}
M, & \text{if } \chi = 1_G,\\
M/I_{\chi}, & \text{otherwise.}
\end{cases}
\]
Since $I_\chi$ is a two-sided ideal of $M$
for every nontrivial character
$\chi\in\widehat{G}$, the Rees quotient
$M/I_\chi$ is well-defined.
Since $G$ is abelian, we have
$G_{ga}=G_a$ for every $a\in M$ and
$g\in G$. Hence $I_\chi$ is a union
of $G$-orbits and is therefore compatible
with the equivalence relation defining $M/G$.
Consequently, multiplication on $M_\chi/G$
is well-defined.

Note that $M_{\chi}/G$ is obtained by
adjoining an identity to a nilpotent
semigroup.
If $m\in M\setminus I_\chi$, write
$m=gm_i$ with $g\in G$ and define
\[
\chi(m)=\chi(g).
\]
Since $m\notin I_\chi$, we have
\(G_i=G_m\subseteq\ker\chi.\)
Thus, the definition is well-defined:
if $m=hm_i$ as well, then
$h^{-1}g\in G_i\subseteq\ker\chi$,
and hence $\chi(g)=\chi(h)$.

Let
\[
J_\chi=\{\,i\mid G_i\subseteq\ker\chi\,\}.
\]

We now generalize
\cite[Proposition~6.9]{Ste-Fac-det}
to our setting.
We begin by establishing two elementary
identities that will be used throughout
this section.

\begin{lem}\label{lem:character-idempotent-action}
Let $\chi\in\widehat{G}$. Then the
following hold.
\begin{enumerate}
\item For every $g\in G$, we have
\(ge_\chi=e_\chi g=\chi(g)e_\chi.\)
\item For every $1\leq i\leq r$, we have
\(e_\chi\mathbb{C}Gm_i
=
\mathbb{C}e_\chi m_i.\)
\end{enumerate}
\end{lem}

\begin{proof}
For every $g\in G$, putting $k=hg$,
we obtain
\[
\begin{aligned}
e_\chi g
&=
\frac{1}{|G|}
\sum_{h\in G}\overline{\chi(h)}hg=
\frac{1}{|G|}
\sum_{k\in G}
\overline{\chi(kg^{-1})}k\\
&=
\frac{1}{|G|}
\sum_{k\in G}
\overline{\chi(k)}
\overline{\chi(g^{-1})}k=
\frac{\chi(g)}{|G|}
\sum_{k\in G}\overline{\chi(k)}k=\chi(g)e_\chi,
\end{aligned}
\]
where we have used the fact that
$\chi$ is a one-dimensional character
of a finite group, and hence
\(\overline{\chi(g^{-1})}=\chi(g).\)
Since $\mathbb{C}G$ is commutative,
we obtain
\[
ge_\chi=e_\chi g=\chi(g)e_\chi.
\]

To prove the second assertion, let
$v\in\mathbb{C}Gm_i$. Then we can write
\[
v=\sum_{g\in G}\alpha_g gm_i,
\qquad \alpha_g\in\mathbb{C}.
\]
By the first assertion, we obtain
\[
e_\chi v
=\sum_{g\in G}\alpha_g e_\chi gm_i
=\sum_{g\in G}\alpha_g\chi(g)e_\chi m_i
=\left(\sum_{g\in G}\alpha_g\chi(g)\right)
e_\chi m_i.
\]
Consequently,
\(
e_\chi\mathbb{C}Gm_i
\subseteq\mathbb{C}e_\chi m_i.
\)
Conversely, since $m_i\in\mathbb{C}Gm_i$,
we have
\(\mathbb{C}e_\chi m_i
\subseteq e_\chi\mathbb{C}Gm_i.\)
Hence
\[
e_\chi\mathbb{C}Gm_i
=
\mathbb{C}e_\chi m_i.
\]
\end{proof}

Using the preceding lemma, we now
determine the unique right character
associated with each $\chi\in\widehat{G}$
and $i\in J_\chi$.

\begin{lem}
Let $\chi\in\widehat{G}$ and
$1\leq i\leq r$.
Then the following hold.
\begin{enumerate}
\item
If $i\notin J_\chi$, then
$e_\chi m_i=0$ and
\(e_\chi\mathbb{C}Gm_i
=
\mathbb{C}e_\chi m_i
=
0.\)

\item
If $i\in J_\chi$, then
$e_\chi m_i\neq0$ and there exists
a unique character $\psi\in\widehat{G}$
such that
\(\psi(g)=\chi(m_i g)\) for every \(g\in G.\)

Moreover,
\[
e_\chi\mathbb{C}Gm_i e_\psi
=
e_\chi\mathbb{C}Gm_i
=
\mathbb{C}e_\chi m_i,
\]
and
\[
e_\chi\mathbb{C}Gm_i e_\varphi=0
\qquad(\varphi\neq\psi).
\]
\end{enumerate}
\end{lem}

\begin{proof}
Suppose first that $i\notin J_\chi$.
Then there exists $h\in G_i$ such that
$\chi(h)\neq1$.
Since $hm_i=m_i$, by
Lemma~\ref{lem:character-idempotent-action},
we obtain
\[
e_\chi m_i
=
e_\chi hm_i
=
\chi(h)e_\chi m_i.
\]
Since $\chi(h)\neq1$, it follows that
$e_\chi m_i=0$.
Consequently, by the same lemma,
\(e_\chi\mathbb{C}Gm_i
=
\mathbb{C}e_\chi m_i
=
0.\)

Suppose now that $i\in J_\chi$.

As left $\mathbb{C}G$-modules, we have
\[
\mathbb{C}Gm_i
\cong\mathbb{C}[G/G_i]
\cong\operatorname{Ind}_{G_i}^{G}
\mathbf{1}_{G_i},
\]
where $\mathbf{1}_{G_i}$ denotes the
trivial representation of $G_i$.

By Frobenius reciprocity, the multiplicity
of $\chi$ in $\mathbb{C}Gm_i$ is
\[
\left\langle
\chi,\operatorname{Ind}_{G_i}^{G}
\mathbf{1}_{G_i}
\right\rangle_G=
\left\langle
\operatorname{Res}_{G_i}^{G}\chi,
\mathbf{1}_{G_i}
\right\rangle_{G_i}=
\frac{1}{|G_i|}
\sum_{h\in G_i}\chi(h).
\]
Since $i\in J_\chi$, we have
$G_i\subseteq\ker\chi$, and hence
$\chi(h)=1$ for every $h\in G_i$.
Therefore, the multiplicity of $\chi$
in $\mathbb{C}Gm_i$ is $1$.
Since $\chi$ is one-dimensional, we obtain
\(\dim_{\mathbb{C}}(e_\chi\mathbb{C}Gm_i)=1.\)
Moreover, by Lemma~\ref{lem:character-idempotent-action}, we have 
\(e_\chi\mathbb{C}Gm_i
=
\mathbb{C}e_\chi m_i.\)
Consequently,
\(\dim_{\mathbb{C}}(\mathbb{C}e_\chi m_i)=1,\)
which implies that $e_\chi m_i\neq0$.

Since multiplication on $M/G$ is
well-defined, we have
\(Gm_i g=Gm_i\) for every \(g\in G\).
Consequently, $\mathbb{C}Gm_i$ is a
$\mathbb{C}G$-bimodule, and hence
$e_\chi\mathbb{C}Gm_i$ is a
one-dimensional right $\mathbb{C}G$-module.
Thus, there exists a unique character
$\psi\in\widehat{G}$ such that
\[
e_\chi m_i g=\psi(g)e_\chi m_i
\qquad(g\in G).
\]
%
%
%

On the other hand, for every $g\in G$,
there exists $h\in G$ such that
$m_i g=hm_i$. 
Consequently,
\[
e_\chi m_i g
=e_\chi hm_i
=\chi(h)e_\chi m_i
=\chi(m_i g)e_\chi m_i.
\]
Since $e_\chi m_i\neq0$, it follows that
\(\psi(g)=\chi(m_i g)\) for every \(g\in G\).

Finally, for every $\varphi\in\widehat{G}$,
we have
\[
\begin{aligned}
e_\chi m_i e_\varphi
&=
\frac{1}{|G|}
\sum_{g\in G}
\overline{\varphi(g)}e_\chi m_i g=
\frac{1}{|G|}
\sum_{g\in G}
\overline{\varphi(g)}\psi(g)e_\chi m_i\\
&=
\langle\psi,\varphi\rangle_G e_\chi m_i=
\delta_{\psi,\varphi}e_\chi m_i.
\end{aligned}
\]
Consequently,
\[
e_\chi\mathbb{C}Gm_i e_\psi
=
e_\chi\mathbb{C}Gm_i
=
\mathbb{C}e_\chi m_i,
\]
and
\[
e_\chi\mathbb{C}Gm_i e_\varphi=0
\qquad(\varphi\neq\psi).
\]
\end{proof}

For every $\chi,\psi\in\widehat{G}$,
put
\[
J_{\chi,\psi}
=
\{\,i\in J_\chi\mid
\chi(m_i g)=\psi(g)
\text{ for every }g\in G\,\}.
\]
By the preceding lemma, we have
\[
J_\chi
=
\bigsqcup_{\psi\in\widehat{G}}
J_{\chi,\psi}.
\]

We now describe a basis for each
component $e_\chi\mathbb{C}_0M e_\psi$
and determine the multiplication of
the corresponding basis elements.

\begin{prop}\label{prop:character-basis}
Let $\chi,\psi\in\widehat{G}$.
Then the following hold.
\begin{enumerate}
\item
If $J_{\chi,\psi}=\emptyset$, then
$e_\chi\mathbb{C}_0M e_\psi=0$.
Otherwise, a basis $B_{\chi,\psi}$ for
$e_\chi\mathbb{C}_0M e_\psi$
consists of the elements
\[
m_{i,\chi,\psi}
=
e_\chi m_i e_\psi
=
e_\chi m_i
=
\frac{1}{|Gm_i|}
\sum_{m\in Gm_i}
\overline{\chi(m)}m,
\]
with $i\in J_{\chi,\psi}$.

\item
For $\chi,\psi,\varphi,\eta\in\widehat{G}$,
$i\in J_{\chi,\psi}$ and
$j\in J_{\varphi,\eta}$, we have
\[
m_{i,\chi,\psi}m_{j,\varphi,\eta}
=
\begin{cases}
\chi(m_im_j)m_{f(i,j),\chi,\eta},
&
\begin{array}{l}
\psi=\varphi\text{ and}\\
m_im_j\notin I_\chi\cup\{z\},
\end{array}
\\[2mm]
0,&\text{otherwise}.
\end{cases}
\]
In the nonzero case, we have
$f(i,j)\in J_{\chi,\eta}$.
\end{enumerate}
\end{prop}

\begin{proof}
To prove the first assertion, we first
determine when the component
$e_\chi\mathbb{C}_0M e_\psi$ is nonzero.
We have
\[
\mathbb{C}_0M
=
\bigoplus_{i=1}^{r}\mathbb{C}Gm_i
\]
as left $\mathbb{C}G$-modules.
Moreover, since multiplication on $M/G$
is well-defined, we have
\(Gm_i g=Gm_i\) for every \(g\in G\).
Consequently, each $\mathbb{C}Gm_i$
is a $\mathbb{C}G$-bimodule, and the
above decomposition is in fact a
decomposition of $\mathbb{C}G$-bimodules.

By the preceding lemma and the
definition of $J_{\chi,\psi}$, we have
\[
e_\chi\mathbb{C}Gm_i e_\psi
=
\begin{cases}
\mathbb{C}e_\chi m_i,
&i\in J_{\chi,\psi},\\
0,&i\notin J_{\chi,\psi}.
\end{cases}
\]
Consequently,
\[
e_\chi\mathbb{C}_0M e_\psi
=
\bigoplus_{i=1}^{r}
e_\chi\mathbb{C}Gm_i e_\psi=
\bigoplus_{i\in J_{\chi,\psi}}
\mathbb{C}e_\chi m_i.
\]
In particular, if $J_{\chi,\psi}=\emptyset$,
then
\(e_\chi\mathbb{C}_0M e_\psi=0.\)

Suppose now that $J_{\chi,\psi}\neq\emptyset$.
Since, by the preceding lemma,
$e_\chi m_i\neq0$ for every
$i\in J_{\chi,\psi}$, we conclude that
\[
B_{\chi,\psi}
=
\{e_\chi m_i e_\psi\mid i\in J_{\chi,\psi}\}
=
\{e_\chi m_i\mid i\in J_{\chi,\psi}\}
\]
is a basis for
$e_\chi\mathbb{C}_0M e_\psi$.

Let $i\in J_{\chi,\psi}$ and let $T$
be a set of coset representatives
for $G/G_i$. Since
$G_i\subseteq\ker\chi$, we obtain
\[
\begin{aligned}
e_\chi m_i
&=
\frac{1}{|G|}
\sum_{g\in G}\overline{\chi(g)}gm_i=
\frac{1}{|G|}
\sum_{h\in T}\overline{\chi(h)}h
\sum_{u\in G_i}\overline{\chi(u)}um_i\\
&=
\frac{|G_i|}{|G|}
\sum_{h\in T}\overline{\chi(h)}hm_i=
\frac{1}{|Gm_i|}
\sum_{m\in Gm_i}\overline{\chi(m)}m.
\end{aligned}
\]
This completes the proof of the
first assertion.

To prove the second assertion, observe that
\[
m_{i,\chi,\psi}m_{j,\varphi,\eta}
=e_\chi m_i e_\psi e_\varphi m_j e_\eta=\delta_{\psi,\varphi}
e_\chi m_i e_\psi m_j e_\eta=\delta_{\psi,\varphi}
e_\chi m_im_j e_\eta.
\]
Thus, the product is zero if
$\psi\neq\varphi$.

Suppose that $\psi=\varphi$.
Since $j\in J_{\psi,\eta}$, we have
\(e_\psi m_j e_\eta=e_\psi m_j.\)
Consequently,
\[
e_\chi m_im_j e_\eta
=e_\chi m_i e_\psi m_j e_\eta\\
=e_\chi m_i e_\psi m_j\\
=e_\chi m_im_j.
\]

If $m_im_j=z$, then
$e_\chi m_im_j=0$ in $\mathbb{C}_0M$.
Suppose that $m_im_j\neq z$ and write
\(m_im_j=hm_{f(i,j)}\)
for some $h\in G$.
By Lemma~\ref{lem:character-idempotent-action},
we obtain
\[
e_\chi m_im_j
=
\chi(h)e_\chi m_{f(i,j)}.
\]

If $m_im_j\in I_\chi$, then
$f(i,j)\notin J_\chi$, and hence,
by the first part of the proof,
$e_\chi m_{f(i,j)}=0$.
Consequently, the product is zero.

Otherwise, we have $f(i,j)\in J_\chi$,
and hence $e_\chi m_{f(i,j)}\neq0$.
Moreover,
\[
e_\chi m_im_j e_\eta
=e_\chi hm_{f(i,j)}e_\eta\\
=\chi(h)e_\chi m_{f(i,j)}e_\eta\\
=\chi(m_im_j)
e_\chi m_{f(i,j)}e_\eta.
\]
Since
\[
e_\chi m_im_j e_\eta
=
e_\chi m_im_j
=
\chi(h)e_\chi m_{f(i,j)}
\neq0,
\]
it follows from the preceding lemma that
$f(i,j)\in J_{\chi,\eta}$.
Consequently,
\[
m_{i,\chi,\psi}m_{j,\psi,\eta}
=
\chi(m_im_j)m_{f(i,j),\chi,\eta},
\]
as required.
\end{proof}

The preceding proposition enables us to
describe $\mathbb{C}_0M$ as a contracted
twisted semigroup algebra, thereby
generalizing the second assertion of
\cite[Proposition~6.9]{Ste-Fac-det}
to our setting.

Let
\[
T=
\{t_{i,\chi,\psi}\mid
\chi,\psi\in\widehat{G},\
i\in J_{\chi,\psi}\}
\sqcup\{0\}.
\]
Define multiplication on $T$ by
\[
t_{i,\chi,\psi}t_{j,\varphi,\eta}
=
\begin{cases}
t_{f(i,j),\chi,\eta},
&
\begin{array}{l}
\psi=\varphi\text{ and}\\
m_im_j\notin I_\chi\cup\{z\},
\end{array}
\\[2mm]
0,&\text{otherwise},
\end{cases}
\]
and let $0$ be the zero element of $T$.

By the second assertion of the preceding
proposition, this multiplication is
well-defined.

\begin{lem}
With the multiplication defined above,
$T$ is a finite semigroup with zero.
\end{lem}

\begin{proof}
For every nonzero element
$t=t_{i,\chi,\psi}\in T$, put
$b_t=m_{i,\chi,\psi}$, and put $b_0=0$.
By the preceding proposition, the elements
$b_t$, with $t\in T\setminus\{0\}$,
form a basis for $\mathbb{C}_0M$.
Moreover, for every $s,t\in T$, we have
\[
b_sb_t=
\begin{cases}
\lambda b_{st},&st\neq0,\\
0,&st=0,
\end{cases}
\]
for some $\lambda\in\mathbb{C}^{\times}$
in the nonzero case.

Let $s,t,u\in T$.
By associativity in $\mathbb{C}_0M$,
we have
\[
(b_sb_t)b_u=b_s(b_tb_u).
\]
Consequently, $(st)u=0$ if and only if
$s(tu)=0$.

In the nonzero case, write
\(s=t_{i,\chi,\psi}\), \(t=t_{j,\psi,\varphi}\), and \(u=t_{k,\varphi,\eta}\).
By the definition of multiplication on $T$,
we have
\[
(st)u=t_{f(f(i,j),k),\chi,\eta}
\]
and
\[
s(tu)=t_{f(i,f(j,k)),\chi,\eta}.
\]
Since multiplication on $M/G$ is
associative, we have
\[
f(f(i,j),k)=f(i,f(j,k)),
\]
and hence $(st)u=s(tu)$.

Thus, multiplication on $T$ is
associative, and consequently $T$
is a finite semigroup with zero.
\end{proof}

Define a function
\[
c:\{(s,t)\in T\times T\mid st\neq0\}
\longrightarrow\mathbb{C}^{\times}
\]
by
\[
c(t_{i,\chi,\psi},t_{j,\psi,\eta})
=
\chi(m_im_j)
\]
whenever
$t_{i,\chi,\psi}t_{j,\psi,\eta}\neq0$.

We now obtain the following result.

\begin{prop}
The function $c$ is a twisting function
on $T$, and
\[
\mathbb{C}_0M\cong\mathbb{C}_0(T,c).
\]
Furthermore, if $m_im_j=m_{f(i,j)}$
whenever $m_im_j\neq z$, then
\(\mathbb{C}_0M\cong\mathbb{C}_0T.\)
\end{prop}

\begin{proof}
The associativity of multiplication in
$\mathbb{C}_0M$ implies that
\[
c(s,t)c(st,u)=c(t,u)c(s,tu)
\]
whenever $stu\neq0$.
Hence $c$ is a twisting function on $T$.

By the multiplication formula for the
basis elements, the linear extension
of the map $t\mapsto b_t$ defines
the desired algebra isomorphism.

Finally, if $m_im_j=m_{f(i,j)}$
whenever $m_im_j\neq z$, then
$c$ is trivial, and consequently
$\mathbb{C}_0M\cong\mathbb{C}_0T$.
\end{proof}

%
%
%

We now investigate the relationship
between the contracted determinants
$\widetilde{\theta}_M$ and
$\widetilde{\theta}_{T,c}$.

Let $B_0=M\setminus\{z\}$ and put
\[
C_M=C(\mathbb{C}_0M,B_0)
\]
and
\[
C_{T,c}=C(\mathbb{C}_0(T,c),T\setminus\{0\}).
\]
Thus,
\(\widetilde{\theta}_M=\det C_M\) and \(\widetilde{\theta}_{T,c}=\det C_{T,c}.\)

\begin{prop}
With respect to the basis
$B=\{b_t\mid t\in T\setminus\{0\}\}$,
we have
\(\theta_{\mathbb{C}_0M,B}
=
\widetilde{\theta}_{T,c},\)
under the identification of the
variables corresponding to $b_t$ and $t$.
\end{prop}

\begin{proof}
Since the isomorphism established in
the preceding proposition maps the
canonical basis of $\mathbb{C}_0(T,c)$
onto the basis $B$ of $\mathbb{C}_0M$,
we have
\[
C(\mathbb{C}_0M,B)=C_{T,c}
\]
under the identification of the
corresponding variables.
Taking determinants, we obtain
\(\theta_{\mathbb{C}_0M,B}
=
\widetilde{\theta}_{T,c}.\)
\end{proof}

Let $P=(p_{m,t})$ be the change-of-basis
matrix whose columns are the coordinates
of the elements of $B$ with respect to
$B_0$. Thus,
\[
m_t=\sum_{m\in B_0}p_{m,t}m.
\]

%
%

Thus, each column contains the coordinates of the corresponding element of \(B\) with respect to \(B_0\).

Let $x_m$ and $y_t$ denote the variables
corresponding to $m\in B_0$ and
$t\in T\setminus\{0\}$, respectively.
Define the substitution $\sigma$ by
\[
\sigma(y_t)=\sum_{m\in B_0}p_{m,t}x_m.
\]

\begin{prop}
With the above notation, we have
\[
\widetilde{\theta}_M
=
(\det P)^{-2}
\sigma(\widetilde{\theta}_{T,c}).
\]
\end{prop}
\begin{proof}
Let
\[
\lambda_x:A\longrightarrow
\mathbb{C}[x_m\mid m\in B_0]
\]
be the linear map determined by
$\lambda_x(m)=x_m$ for every $m\in B_0$.

By linearity and the definition of
$\sigma$, we have
\[
\lambda_x(m_t)
=\sum_{m\in B_0}p_{m,t}x_m
=\sigma(y_t).
\]

By the preceding proposition, for every
$s,t\in T\setminus\{0\}$, we have
\[
\begin{aligned}
\big(\sigma(C_{T,c})\big)_{s,t}
&=\lambda_x(m_sm_t)\\
&=\sum_{m,n\in B_0}
p_{m,s}p_{n,t}\lambda_x(mn)\\
&=\sum_{m,n\in B_0}
p_{m,s}(C_M)_{m,n}p_{n,t}\\
&=(P^{\mathsf T}C_MP)_{s,t}.
\end{aligned}
\]
Consequently,
\(\sigma(C_{T,c})=P^{\mathsf T}C_MP.\)

Since $\sigma$ is a polynomial ring
homomorphism, we obtain
\[
\sigma(\widetilde{\theta}_{T,c})
=\sigma(\det C_{T,c})\\
=\det(\sigma(C_{T,c}))\\
=\det(P^{\mathsf T}C_MP)\\
=(\det P)^2\widetilde{\theta}_M.
\]
Since $P$ is invertible, the desired
equality follows.
\end{proof}

We now determine the matrix $P$
explicitly in order to compute
$(\det P)^{-2}$.

For each $t=t_{i,\chi,\psi}\in T\setminus\{0\}$,
put
\(m_t=m_{i,\chi,\psi}.\)
By Proposition~\ref{prop:character-basis}(1),
for $t=t_{i,\chi,\psi}$, we have
\[
m_t=m_{i,\chi,\psi}
=
\frac{1}{|Gm_i|}
\sum_{m\in Gm_i}
\overline{\chi(m)}m.
\]
Comparing this expression with
\[
m_{t_{i,\chi,\psi}}
=
\sum_{m\in B_0}p_{m,t_{i,\chi,\psi}}m,
\]
and using the linear independence of
the elements of $B_0$, we obtain
\[
p_{m,t_{i,\chi,\psi}}
=
\begin{cases}
\dfrac{\overline{\chi(m)}}{|Gm_i|},
&m\in Gm_i,\\[2mm]
0,&\text{otherwise}.
\end{cases}
\]

Since the orbits $Gm_1,\ldots,Gm_r$
form a partition of $B_0$, by suitably
ordering the rows and columns, we may
assume that
\[
P=\operatorname{diag}(P_1,\ldots,P_r),
\]
where $P_i$ is the block whose rows
are indexed by the elements of $Gm_i$
and whose columns are indexed by the
elements $t_{i,\chi,\psi}$ of
$T\setminus\{0\}$.

Consequently,
\[
(\det P)^2=
\prod_{i=1}^{r}(\det P_i)^2.
\]

Put $H_i=G/G_i$ and $n_i=|H_i|$.
By the orbit-stabilizer theorem,
we have
\(n_i=|Gm_i|.\)
Since the characters $\chi\in\widehat{G}$
satisfying $G_i\subseteq\ker\chi$
correspond precisely to the characters
of $H_i$, the columns of $P_i$ can be
indexed by $\widehat{H_i}$.
As $H_i$ is abelian, we have
\(|\widehat{H_i}|=|H_i|=n_i.\)
Consequently, $P_i$ is an
$n_i\times n_i$-matrix.

Under the identification of $Gm_i$
with $H_i$, we have
\[
P_i=
\frac{1}{n_i}
\left(\overline{\chi(h)}\right)_{
h\in H_i,\,
\chi\in\widehat{H_i}}.
\]

For $\chi,\psi\in\widehat{H_i}$,
by the orthogonality relations of
characters, we have
\[
\begin{aligned}
(P_i^{\mathsf T}P_i)_{\chi,\psi}
&=
\frac{1}{n_i^2}
\sum_{h\in H_i}
\overline{\chi(h)}\,
\overline{\psi(h)}\\
&=
\frac{1}{n_i^2}
\sum_{h\in H_i}
\overline{(\chi\psi)(h)}\\
&=
\begin{cases}
\dfrac{1}{n_i},&\psi=\chi^{-1},\\[2mm]
0,&\text{otherwise}.
\end{cases}
\end{aligned}
\]

Let $Q_i$ be the permutation matrix
corresponding to the permutation
$\chi\mapsto\chi^{-1}$ of
$\widehat{H_i}$.
Consequently,
\(P_i^{\mathsf T}P_i
=
\frac{1}{n_i}Q_i.\)
Taking determinants, we obtain
\[
(\det P_i)^2
=
n_i^{-n_i}\det Q_i.
\]

Put
\[
r_i=
|\{\chi\in\widehat{H_i}\mid\chi^2=1\}|.
\]
Since the permutation
$\chi\mapsto\chi^{-1}$ is an involution,
it consists of $r_i$ fixed points and
$(n_i-r_i)/2$ disjoint transpositions.
Consequently,
\(\det Q_i=(-1)^{(n_i-r_i)/2}.\)
It follows that
\[
(\det P_i)^2
=
(-1)^{(n_i-r_i)/2}n_i^{-n_i}.
\]

Since
\[
(\det P)^2
=
\prod_{i=1}^{r}(\det P_i)^2,
\]
we obtain
\[
(\det P)^{-2}
=
\prod_{i=1}^{r}
(-1)^{(n_i-r_i)/2}n_i^{n_i}.
\]

The preceding discussion establishes
the following proposition.

\begin{prop}\label{prop:change-of-basis-determinant}
With the above notation, we have
\[
(\det P)^{-2}
=
\prod_{i=1}^{r}
(-1)^{(n_i-r_i)/2}n_i^{n_i}.
\]
\end{prop}

Having determined $(\det P)^{-2}$,
we now turn to the computation of
$\widetilde{\theta}_{T,c}$.
To this end, we first investigate the
structure of $\operatorname{Ann}_r(J)$
under the assumption that $A$ is
Frobenius.

Since $A$ is Frobenius, we have
\(\operatorname{Ann}_r(J)\cong\mathbb{C}G\)
as left $\mathbb{C}G$-modules.
Let
\[
\Phi:\mathbb{C}G\longrightarrow
\operatorname{Ann}_r(J)
\]
be an isomorphism of left
$\mathbb{C}G$-modules.
Since $\Phi$ is a module homomorphism,
for every $v\in\mathbb{C}G$, we have
\(\Phi(e_\chi v)=e_\chi\Phi(v).\)
Consequently, by restricting $\Phi$,
we obtain an isomorphism
\[
e_\chi\mathbb{C}G
\cong
e_\chi\operatorname{Ann}_r(J).
\]
On the other hand, by
Lemma~\ref{lem:character-idempotent-action},
we have
\(e_\chi\mathbb{C}G=\mathbb{C}e_\chi.\)
Since $e_\chi\neq0$, it follows that
\[
\dim_{\mathbb{C}}
(e_\chi\operatorname{Ann}_r(J))
=
\dim_{\mathbb{C}}(\mathbb{C}e_\chi)
=1.
\]
For each $\chi\in\widehat{G}$, choose
a nonzero element
$v_\chi\in e_\chi\operatorname{Ann}_r(J)$.
Since the $e_\chi$ are pairwise
orthogonal idempotents whose sum is $1$,
we obtain
\[
\operatorname{Soc}({}_AA)
=\operatorname{Ann}_r(J)\\
=\bigoplus_{\chi\in\widehat{G}}
e_\chi\operatorname{Ann}_r(J)\\
=\bigoplus_{\chi\in\widehat{G}}
\mathbb{C}v_\chi.
\]
Since $v_\chi\in e_\chi\operatorname{Ann}_r(J)$,
we have $e_\chi v_\chi=v_\chi$.
Consequently, by
Lemma~\ref{lem:character-idempotent-action},
for every $g\in G$, we have
\[
gv_\chi
=ge_\chi v_\chi
=\chi(g)e_\chi v_\chi
=\chi(g)v_\chi.
\]
Moreover, since
$v_\chi\in\operatorname{Ann}_r(J)$,
we have $Jv_\chi=0$.
Since $A=\mathbb{C}G\oplus J$ as vector
spaces, $\mathbb{C}v_\chi$ is a
one-dimensional left $A$-module,
and hence it is simple.
Furthermore, since distinct characters
of $G$ give rise to nonisomorphic
simple $\mathbb{C}G$-modules, the simple
left $A$-modules $\mathbb{C}v_\chi$,
with $\chi\in\widehat{G}$, are pairwise
nonisomorphic.

%

Using the above description of the
components of $\operatorname{Ann}_r(J)$,
we now characterize the linear
functionals on $A$ that give rise
to nondegenerate bilinear forms.

\begin{lem}\label{nonden-vx}
Suppose that $A$ is Frobenius.
For each $\chi\in\widehat{G}$,
let $v_\chi$ be a nonzero element of
$e_\chi\operatorname{Ann}_r(J)$.
Then, for every linear functional
$\lambda:A\longrightarrow\mathbb{C}$,
the bilinear form
\[
(a,b)\longmapsto\lambda(ab)
\]
is nondegenerate if and only if
\(\lambda(v_\chi)\neq0.\)
\end{lem}

\begin{proof}
By the preceding discussion, the minimal
nonzero left ideals of $A$ are precisely
the ideals $\mathbb{C}v_\chi$, with
$\chi\in\widehat{G}$.
Since every nonzero left ideal of $A$
contains a minimal nonzero left ideal,
$\ker\lambda$ contains no nonzero left
ideal if and only if
\(\lambda(v_\chi)\neq0.\)
The assertion now follows from the
characterization of nondegenerate
bilinear forms of the form
$(a,b)\mapsto\lambda(ab)$.
\end{proof}

We now use the preceding lemma to
describe the irreducible factors of
the contracted determinant
$\widetilde{\theta}_{T,c}$.

Suppose that $A$ is Frobenius.
For each $\chi\in\widehat{G}$,
choose a nonzero element
$v_\chi\in e_\chi\operatorname{Ann}_r(J)$
and write
\[
v_\chi=
\sum_{t\in T\setminus\{0\}}
a_{\chi,t}b_t,
\]
where $a_{\chi,t}\in\mathbb{C}$.
Define the nonzero linear polynomial
\[
L_\chi=
\sum_{t\in T\setminus\{0\}}
a_{\chi,t}y_t.
\]

Since
$v_\chi\in e_\chi\operatorname{Ann}_r(J)
\subseteq e_\chi A$
and
\(A=\bigoplus_{\varphi\in\widehat{G}}
e_\varphi A,\)
we have
\(a_{\chi,t_{i,\varphi,\psi}}=0\) whenever \(\varphi\neq\chi.\)
Consequently,
\[
L_\chi=
\sum_{\psi\in\widehat{G}}
\sum_{i\in J_{\chi,\psi}}
a_{\chi,t_{i,\chi,\psi}}
y_{t_{i,\chi,\psi}}.
\]
Thus, for distinct characters
$\chi,\varphi\in\widehat{G}$,
the nonzero linear polynomials
$L_\chi$ and $L_\varphi$ involve
disjoint sets of variables.
In particular, each $L_\chi$ is
irreducible, and no two of these
polynomials are nonzero constant
multiples of one another.

For any family of complex numbers
$\boldsymbol{\alpha}
=(\alpha_t)_{t\in T\setminus\{0\}}$,
let
$\lambda_{\boldsymbol{\alpha}}:
A\longrightarrow\mathbb{C}$
be the linear functional determined by
\[
\lambda_{\boldsymbol{\alpha}}(b_t)
=\alpha_t
\qquad(t\in T\setminus\{0\}).
\]
Then, for every $\chi\in\widehat{G}$,
we have
\[
\lambda_{\boldsymbol{\alpha}}(v_\chi)
=
\sum_{t\in T\setminus\{0\}}
a_{\chi,t}
\lambda_{\boldsymbol{\alpha}}(b_t)
=
\sum_{t\in T\setminus\{0\}}
a_{\chi,t}\alpha_t
=L_\chi(\boldsymbol{\alpha}).
\]

Consequently, by Lemma~\ref{nonden-vx},
we have
\(\widetilde{\theta}_{T,c}
(\boldsymbol{\alpha})\neq0\)
if and only if
\(L_\chi(\boldsymbol{\alpha})\neq0\), for every \(\chi\in\widehat{G}\).

For a polynomial
$f\in\mathbb{C}[y_t\mid t\in T\setminus\{0\}]$,
let
\[
V(f)=
\{\boldsymbol{\alpha}\in
\mathbb{C}^{|T|-1}
\mid f(\boldsymbol{\alpha})=0\}
\]
denote its zero set.
Consequently,
\[
V(\widetilde{\theta}_{T,c})
=
\bigcup_{\chi\in\widehat{G}}V(L_\chi)
=
V\left(
\prod_{\chi\in\widehat{G}}L_\chi
\right).
\]

Since the polynomials $L_\chi$ are
pairwise nonassociate irreducible
polynomials, it follows from Hilbert's
Nullstellensatz (see \cite[Chapter~4, Section~2, Theorem~6]{MR4952933}) that
\[
\widetilde{\theta}_{T,c}
=
K\prod_{\chi\in\widehat{G}}
L_\chi^{d_\chi},
\]
for some $K\in\mathbb{C}^{\times}$
and positive integers $d_\chi$.

We now determine the exponents
$d_\chi$ and the constant $K$.

For each $\chi\in\widehat{G}$, put
\[
Y_\chi=
\{y_{t_{i,\chi,\psi}}\mid
\psi\in\widehat{G},\
i\in J_{\chi,\psi}\}.
\]

Let $s=t_{i,\chi,\psi}$ and
$t=t_{j,\varphi,\eta}$ be nonzero
elements of $T$.
By the definition of multiplication
on $T$, if $st\neq0$, then
\(st=t_{f(i,j),\chi,\eta},\)
where $f(i,j)\in J_{\chi,\eta}$.
Consequently,
\[
(C_{T,c})_{s,t}
=
\chi(m_im_j)y_{t_{f(i,j),\chi,\eta}}.
\]
Since
$y_{t_{f(i,j),\chi,\eta}}\in Y_\chi$,
every nonzero entry in a row of
$C_{T,c}$ indexed by $t_{i,\chi,\psi}$
is a scalar multiple of a variable
in $Y_\chi$.

Since
\[
\sum_{\psi\in\widehat{G}}
|J_{\chi,\psi}|=|J_\chi|,
\]
there are precisely $|J_\chi|$ such rows.
Moreover, the nonzero entries in the
remaining rows involve only variables
outside $Y_\chi$.

Since each nonzero term in the
determinant expansion contains exactly
one entry from each row, every such
term has degree $|J_\chi|$ with respect
to the variables in $Y_\chi$.
Consequently, $\widetilde{\theta}_{T,c}$
is homogeneous of degree $|J_\chi|$
with respect to these variables.

On the other hand, $L_\chi$ is
homogeneous of degree one with respect
to the variables in $Y_\chi$, whereas
$L_\varphi$ is independent of these
variables whenever $\varphi\neq\chi$.

Hence, comparing the degrees with
respect to the variables in $Y_\chi$
in the equality
\[
\widetilde{\theta}_{T,c}
=
K\prod_{\varphi\in\widehat{G}}
L_\varphi^{d_\varphi},
\]
we obtain
\(d_\chi=|J_\chi|.\)

It remains to determine the constant $K$.

Since $L_\chi\neq0$, for each
$\chi\in\widehat{G}$, choose an element
$t_\chi=t_{i_\chi,\chi,\psi_\chi}$
such that $a_{\chi,t_\chi}\neq0$.

Since the polynomials $L_\chi$ involve
pairwise disjoint sets of variables,
we may define a specialization
$\boldsymbol{\alpha}
=(\alpha_t)_{t\in T\setminus\{0\}}$
by
\[
\alpha_t=
\begin{cases}
a_{\chi,t_\chi}^{-1},
&\text{if }t=t_\chi
\text{ for some }\chi\in\widehat{G},\\
0,&\text{otherwise}.
\end{cases}
\]
Consequently,
\[
L_\chi(\boldsymbol{\alpha})
=a_{\chi,t_\chi}\alpha_{t_\chi}
=1
\qquad(\chi\in\widehat{G}).
\]

Let $D=C_{T,c}(\boldsymbol{\alpha})$.
By the definition of $C_{T,c}$ and
our choice of $\boldsymbol{\alpha}$,
we have
\[
D_{s,t}=
\begin{cases}
\dfrac{c(s,t)}{a_{\chi,t_\chi}},
&\text{if }st=t_\chi
\text{ for some }\chi\in\widehat{G},\\[2mm]
0,&\text{otherwise}.
\end{cases}
\]

Since
\[
\widetilde{\theta}_{T,c}
=
K\prod_{\chi\in\widehat{G}}
L_\chi^{|J_\chi|},
\]
evaluating at $\boldsymbol{\alpha}$
gives
\[
K=
\widetilde{\theta}_{T,c}
(\boldsymbol{\alpha})
=\det D.
\]
Therefore,
\[
\widetilde{\theta}_{T,c}
=
\det D
\prod_{\chi\in\widehat{G}}
L_\chi^{|J_\chi|}.
\]

We are now in a position to generalize
the third assertion of
\cite[Proposition~6.9]{Ste-Fac-det},
which is based on the determinant
formula for twisted contracted monoid
algebras of nilpotent semigroups with
an adjoined identity established in
\cite[Theorem~5.2]{Ste-Fac-det}.

\begin{prop}
The contracted twisted determinant
$\widetilde{\theta}_{T,c}$ is zero
unless $A$ is Frobenius.

Suppose that $A$ is Frobenius.
For each $\chi\in\widehat{G}$, choose
a nonzero element
$v_\chi\in e_\chi\operatorname{Ann}_r(J)$
and write
\[
v_\chi=
\sum_{\psi\in\widehat{G}}
\sum_{i\in J_{\chi,\psi}}
a_{\chi,t_{i,\chi,\psi}}
b_{t_{i,\chi,\psi}}.
\]
Choose an element
$t_\chi=t_{i_\chi,\chi,\psi_\chi}$
such that $a_{\chi,t_\chi}\neq0$,
and normalize $v_\chi$ so that
$a_{\chi,t_\chi}=1$.
Put
\[
L_\chi=
\sum_{\psi\in\widehat{G}}
\sum_{i\in J_{\chi,\psi}}
a_{\chi,t_{i,\chi,\psi}}
y_{t_{i,\chi,\psi}}.
\]
Then
\[
\widetilde{\theta}_{T,c}
=
\det D
\prod_{\chi\in\widehat{G}}
L_\chi^{|J_\chi|},
\]
where $D$ is the
$(|T|-1)\times(|T|-1)$-matrix
whose rows and columns are indexed by
$T\setminus\{0\}$, with entries
\[
D_{s,t}
=
\begin{cases}
c(s,t),
&\text{if }st=t_\chi
\text{ for some }\chi\in\widehat{G},\\
0,&\text{otherwise}.
\end{cases}
\]
Moreover, if $c$ is trivial, then
$D$ is a $0/1$-matrix and
$\det D\in\mathbb{Z}$.
\end{prop}

Note that the uniqueness of the annihilating
element in the corresponding quotient
semigroup appears explicitly in
\cite[Proposition~6.9(3)]{Ste-Fac-det}.
In our setting, the uniqueness of the
$G$-orbit of nonzero right annihilating
elements of $N$, established in
Lemma~\ref{lem:unique-annihilating-orbit},
is already a consequence of
\[
\dim_{\mathbb{C}}
e_{\chi_0}\operatorname{Ann}_r(J)=1,
\]
where $\chi_0$ is the trivial character
of $G$.
Thus, we do not need to invoke
Lemma~\ref{lem:unique-annihilating-orbit}
explicitly in the present proof.

Now let $S$ be a finite semigroup with
central idempotents such that, for each
$e\in E(S)$, the monoid $\widetilde{H}_e^0$
appearing in the decomposition
\eqref{Thm6.5} satisfies our standing
assumptions.

By the preceding results, the semigroup
determinant of $S$ is equal to the product
of the contracted determinants of
$\widetilde{H}_e^0$, with $e\in E(S)$,
after a suitable substitution of variables.
Hence, the semigroup determinant of $S$
is not identically zero (equivalently,
$\mathbb{C}S$ is a Frobenius algebra;
see \cite[Theorem~2.1]{Ste-Fac-det})
if and only if, for each $e\in E(S)$,
the contracted determinant of
$\widetilde{H}_e^0$ is not identically zero.
By the preceding analysis, this holds
if and only if, for each $e\in E(S)$,
the contracted semigroup algebra
$\mathbb{C}_0\widetilde{H}_e^0$
is Frobenius, or equivalently,
\[
\dim_{\mathbb{C}}
e_\chi\operatorname{Ann}_r(J_e)=1
\qquad(\chi\in\widehat{G_e}),
\]
where $J_e$ denotes the Jacobson radical
of $\mathbb{C}_0\widetilde{H}_e^0$.

We provide an explicit description of
a Frobenius form of $\mathbb{C}S$ in
the case where it is a Frobenius algebra.
For each $e\in E(S)$, let $T_e$ and $c_e$
denote the semigroup and the twisting
function, respectively, associated with
the monoid $\widetilde{H}_e^{\,0}$
by the preceding construction.
Combining \eqref{Thm6.5} with the
preceding algebra isomorphisms, we obtain
an isomorphism of $\mathbb{C}$-algebras
\begin{equation}\label{isoCS2}
\mathbb{C}S
\cong
\prod_{e\in E(S)}
\mathbb{C}_0\widetilde{H}_e^{\,0}
\cong
\prod_{e\in E(S)}
\mathbb{C}_0(T_e,c_e).
\end{equation}

We now combine the preceding results
to obtain an explicit formula for the
semigroup determinant of $S$.

\begin{thm}\label{GenCharS}
Let $S$ be a finite semigroup with central
idempotents such that, for each $e\in E(S)$,
the monoid $\widetilde{H}_e^{\,0}$
satisfies our standing assumptions.

The semigroup determinant $\theta_S$
is identically zero if and only if
$\mathbb{C}S$ is not a Frobenius algebra.

Suppose that $\mathbb{C}S$ is a Frobenius
algebra. Then
\[
\theta_S
=
\prod_{e\in E(S)}
\left(
\det D_e
\prod_{i=1}^{r_e}
(-1)^{(n_{e,i}-r_{e,i})/2}
n_{e,i}^{n_{e,i}}
\prod_{\chi\in\widehat{G_e}}
\bigl((\tau\circ\sigma_e)(L_{e,\chi})\bigr)
^{|J_{e,\chi}|}
\right),
\]
where $D_e$, $n_{e,i}$, $r_{e,i}$,
$L_{e,\chi}$, $J_{e,\chi}$ and $\sigma_e$
are the corresponding objects associated
with the monoid $\widetilde{H}_e^{\,0}$
in the preceding constructions, and
$r_e$ is the number of nonzero
$G_e$-orbits in $\widetilde{H}_e^{\,0}$.
\end{thm}
\begin{proof}
By Proposition~\ref{prop:determinant-Z},
we have
\[
\theta_S
=
\tau\left(
\prod_{e\in E(S)}
\widetilde{\theta}_{\widetilde{H}_e^{\,0}}
\right).
\]
Since $\tau$ is a $\mathbb{C}$-algebra
homomorphism, the desired formula follows
from the preceding computations of
$\widetilde{\theta}_{\widetilde{H}_e^{\,0}}$.
\end{proof}


\subsection{Examples of Determinant Computations}
\subsubsection{The determinant of $M_1$}

We now compute the determinant of the monoid
$M_1$ in Example~\ref{Ex1} using the approach
developed in this section.
Since $E(M_1)=\{0,t\}$, with
\(\widetilde{H}_0=\{0\}\)
 and
\(\widetilde{H}_t=M_1\setminus\{0\},\)
Steinberg's decomposition yields
\[
\mathbb{C}M_1
\cong\mathbb{C}\times\mathbb{C}_0M_1.
\]
Thus, the only nontrivial component arising
from the decomposition is $\mathbb{C}_0M_1$.
We first compute its contracted determinant
$\widetilde{\theta}_{M_1}$ and then apply
the substitution $\tau$ to obtain
$\theta_{M_1}$.

We have
\[
Gm_1=\{t,w,v\},
\qquad
Gm_2=\{y,z,u\},
\]
and
\(G_{1}=G_{2}=\{t\}.\)
Let $\omega=e^{2\pi i/3}$ and write
\(\widehat{G}=\{\chi_0,\chi_1,\chi_2\},\)
where $\chi_k(w)=\omega^k$ for
$k=0,1,2$.
Since both stabilizers are trivial,
we have
\(J_{\chi_k}=\{1,2\}\), for \(k=0,1,2\).

The corresponding character idempotents are
\[
e_{\chi_k}
=\frac{1}{3}
(t+\omega^{-k}w+\omega^{-2k}v).
\]
Since $wy=u$ and $vy=z$, we obtain
\[
e_{\chi_k}y
=\frac{1}{3}
(y+\omega^{-k}u+\omega^{-2k}z).
\]
Moreover, as $yw=vy$, we have
\[
(e_{\chi_k}y)w
=e_{\chi_k}vy
=\omega^{-k}e_{\chi_k}y
=\chi_{-k}(w)e_{\chi_k}y.
\]
Since $G=\langle w\rangle$, it follows that
\((e_{\chi_k}y)g
=\chi_{-k}(g)e_{\chi_k}y\)
for every \(g\in G.\)
Consequently,
\(e_{\chi_k}y
=e_{\chi_k}ye_{\chi_{-k}},\)
where the character indices are taken
modulo $3$.
Consequently,
\[
J_{\chi_k,\chi_l}
=
\begin{cases}
\{1,2\},&\text{if }k=l=0,\\
\{1\},&\text{if }k=l\neq 0,\\
\{2\},&\text{if }l=-k,\ k\neq 0,\\
\emptyset,&\text{otherwise}.
\end{cases}
\]

The corresponding character basis of
$A=\mathbb{C}_0M_1$ is
\[
B=\{e_{\chi_k},e_{\chi_k}y
\mid k=0,1,2\}.
\]

For simplicity, put
\(p_k=t_{1,\chi_k,\chi_k}\) and
\(q_k=t_{2,\chi_k,\chi_{-k}}\)
for \(k=0,1,2.\)
Thus the corresponding semigroup is
\[
T=\{0,p_0,p_1,p_2,q_0,q_1,q_2\},
\]
whose nonzero products are precisely
\(p_kp_k=p_k\),
\(p_kq_k=q_k\), and
\(q_kp_{-k}=q_k\),
for \(k=0,1,2\).
Since
\(m_1m_1=m_1\)
and
\(m_1m_2=m_2m_1=m_2\),
the corresponding twisting function $c$
is trivial. Hence
\(\mathbb{C}_0M_1\cong\mathbb{C}_0T.\)


Put $J=\mathbb{C}_0N$.
Since $N^2=\{0\}$ and the action of
$\mathbb{C}G$ on $J$ is faithful on both
sides, we have
\(\operatorname{Ann}_r(J)
=\operatorname{Ann}_l(J)=J.\)
Furthermore,
\[
e_{\chi_k}\operatorname{Ann}_r(J)
=\mathbb{C}e_{\chi_k}y
\qquad(k=0,1,2).
\]
We choose
\(v_{\chi_k}=e_{\chi_k}y=m_{q_k}.\)
Thus, in our notation, we have
$t_{\chi_k}=q_k$ and
\[
L_{\chi_k}=y_{q_k}
\qquad(k=0,1,2).
\]

With respect to the ordering
$p_0,p_1,p_2,q_0,q_1,q_2$
of the nonzero elements of $T$,
the matrix $D$ is given by
\[
D=
\begin{pmatrix}
0&0&0&1&0&0\\
0&0&0&0&1&0\\
0&0&0&0&0&1\\
1&0&0&0&0&0\\
0&0&1&0&0&0\\
0&1&0&0&0&0
\end{pmatrix}.
\]
Since $\det D=1$, the linear functional
taking the value $1$ on each $m_{q_k}$
and the value $0$ on each $m_{p_k}$
is a Frobenius form.
Hence $A$ is a Frobenius algebra.

Since $|J_{\chi_k}|=2$ for $k=0,1,2$,
our factorization formula yields
\[
\widetilde{\theta}_{T,c}
=\det D
\prod_{k=0}^{2}L_{\chi_k}^{|J_{\chi_k}|}
=y_{q_0}^{2}y_{q_1}^{2}y_{q_2}^{2}.
\]

We now compute the determinant of the
change-of-basis matrix $P$.
Since both nonzero $G$-orbits have
cardinality $3$, we have
\(n_1=n_2=3\), and \(r_1=r_2=1.\)
Consequently,
\[
(\det P)^{-2}
=\prod_{i=1}^{2}
(-1)^{(n_i-r_i)/2}n_i^{n_i}\\
=(-27)^2=729.
\]

Finally, the substitution $\sigma$
associated with the change of basis
satisfies
\[
\sigma(y_{q_k})
=\frac{1}{3}
(y+\omega^{-k}u+\omega^{-2k}z)
\qquad(k=0,1,2),
\]
where, for simplicity, we identify the
variables associated with the elements
of $M_1\setminus\{0\}$ with the elements
themselves.

Therefore,
\[
\begin{aligned}
\widetilde{\theta}_{M_1}
&=(\det P)^{-2}
\sigma(\widetilde{\theta}_{T,c})\\
&=729\prod_{k=0}^{2}
\left(
\frac{y+\omega^{-k}u+\omega^{-2k}z}{3}
\right)^2\\
&=\prod_{k=0}^{2}
(y+\omega^{-k}u+\omega^{-2k}z)^2\\
&=(y+z+u)^2
(y^2+z^2+u^2-yz-yu-zu)^2.
\end{aligned}
\]
Equivalently, we have
\[
\widetilde{\theta}_{M_1}
=(y^3+z^3+u^3-3yzu)^2.
\]

Finally, the substitution $\tau$ arising
from Steinberg's decomposition is given by
\(\tau(x_0)=x_0,\)
\(\tau(a)=a-x_0\)
for \(a\in M_1\setminus\{0\}\),
where $x_0$ denotes the variable associated
with the zero element of $M_1$.

Consequently,
\[
\theta_{M_1}
=\tau(x_0\widetilde{\theta}_{M_1})\\
=x_0(y+z+u-3x_0)^2
(y^2+z^2+u^2-yz-yu-zu)^2.
\]

\subsubsection{The determinant of $M_2$}

We now compute the determinant of the monoid
$M_2$ in Example~\ref{Ex2}.
Since $E(M_2)=\{0,w\}$, with
\(\widetilde{H}_0=\{0\}\)
 and
\(\widetilde{H}_w=M_2\setminus\{0\},\)
Steinberg's decomposition yields
\[
\mathbb{C}M_2
\cong\mathbb{C}\times\mathbb{C}_0M_2.
\]
Thus, we first compute the contracted
determinant $\widetilde{\theta}_{M_2}$.

There are exactly three nonzero $G$-orbits,
with representatives $m_1=w$, $m_2=z$,
and $m_3=y$. We have
\(Gm_1=\{w,v,q\},\)
\(Gm_2=\{z,u,t\},\) and
\(Gm_3=\{y\}.\)
The corresponding stabilizers are
\(G_1=G_2=\{w\}\) and \(G_3=G\).

Let $\omega=e^{2\pi i/3}$ and write
\(\widehat{G}=\{\chi_0,\chi_1,\chi_2\},\)
where $\chi_k(v)=\omega^k$ for
$k=0,1,2$.
Consequently,
\(J_{\chi_0}=\{1,2,3\}\), and
\(J_{\chi_1}=J_{\chi_2}=\{1,2\}.\)

The corresponding character idempotents are
\[
e_{\chi_k}
=\frac{1}{3}
(w+\omega^{-k}v+\omega^{-2k}q).
\]
Since $wz=z$, $vz=t$, and $qz=u$, we obtain
\[
e_{\chi_k}z
=\frac{1}{3}
(z+\omega^{-k}t+\omega^{-2k}u).
\]
Moreover, since $zv=qz$, we have
\((e_{\chi_k}z)v
=e_{\chi_k}qz
=\omega^{-k}e_{\chi_k}z.\)
Thus,
\(e_{\chi_k}z
=e_{\chi_k}ze_{\chi_{-k}},\)
where the character indices are taken
modulo $3$.

Since $y$ is fixed by every element of $G$,
we have
\(e_{\chi_0}y=y,\) and
\(e_{\chi_1}y=e_{\chi_2}y=0\).
Consequently,
\[
J_{\chi_k,\chi_l}
=
\begin{cases}
\{1,2,3\},&\text{if }k=l=0,\\
\{1\},&\text{if }k=l\neq 0,\\
\{2\},&\text{if }l=-k,\ k\neq 0,\\
\emptyset,&\text{otherwise}.
\end{cases}
\]

The corresponding character basis of
$A=\mathbb{C}_0M_2$ is
\[
B=\{e_{\chi_k},e_{\chi_k}z
\mid k=0,1,2\}\cup\{y\}.
\]

For simplicity, put
\(p_k=t_{1,\chi_k,\chi_k}\),
\(q_k=t_{2,\chi_k,\chi_{-k}}\),
for \(k=0,1,2\),
and
\(h=t_{3,\chi_0,\chi_0}.\)
Thus the corresponding semigroup is
\[
T=\{0,p_0,p_1,p_2,q_0,q_1,q_2,h\},
\]
whose nonzero products are precisely
\(p_kp_k=p_k,\)
\(p_kq_k=q_k,\)
\(q_kp_{-k}=q_k\),
for \(k=0,1,2\),
together with
\(p_0h=hp_0=h\) and \(q_0^2=h.\)

Since every nonzero product of the orbit
representatives is again an orbit
representative, the corresponding twisting
function $c$ is trivial. Hence
\(\mathbb{C}_0M_2\cong\mathbb{C}_0T.\)

Put $J=\mathbb{C}_0N$.
From the multiplication in the character
basis, we obtain
\[
\operatorname{Ann}_r(J)
=\operatorname{Ann}_l(J)
=\mathbb{C}y
\oplus\mathbb{C}e_{\chi_1}z
\oplus\mathbb{C}e_{\chi_2}z.
\]
Consequently,
\(e_{\chi_0}\operatorname{Ann}_r(J)
=\mathbb{C}y,\)
and
\(e_{\chi_k}\operatorname{Ann}_r(J)
=\mathbb{C}e_{\chi_k}z\)
for \(k=1,2.\)

We choose
\(v_{\chi_0}=y=m_h\), and
\(v_{\chi_k}=e_{\chi_k}z=m_{q_k}\)
for \(k=1,2\).
Thus, in our notation,
\(t_{\chi_0}=h,\)
\(t_{\chi_1}=q_1,\) and
\(t_{\chi_2}=q_2\),
and the corresponding linear factors are
\(L_{\chi_0}=y_h,\)
\(L_{\chi_1}=y_{q_1},\) and
\(L_{\chi_2}=y_{q_2}.\)

With respect to the ordering
$p_0,p_1,p_2,q_0,q_1,q_2,h$
of the nonzero elements of $T$,
the matrix $D$ is given by
\[
D=
\begin{pmatrix}
0&0&0&0&0&0&1\\
0&0&0&0&1&0&0\\
0&0&0&0&0&1&0\\
0&0&0&1&0&0&0\\
0&0&1&0&0&0&0\\
0&1&0&0&0&0&0\\
1&0&0&0&0&0&0
\end{pmatrix}.
\]
Since $\det D=1$, the linear functional
taking the value $1$ on $m_h$, $m_{q_1}$,
and $m_{q_2}$, and the value $0$ on the
remaining character basis elements,
is a Frobenius form.
Hence $A$ is a Frobenius algebra.

Since
\(|J_{\chi_0}|=3,\) and
\(|J_{\chi_1}|=|J_{\chi_2}|=2,\)
our factorization formula yields
\[
\widetilde{\theta}_{T,c}
=\det D
\prod_{k=0}^{2}L_{\chi_k}^{|J_{\chi_k}|}\\
=y_h^3y_{q_1}^2y_{q_2}^2.
\]

Since the three nonzero $G$-orbits have
cardinalities $3$, $3$, and $1$, respectively,
we have
\(n_1=n_2=3,\) \(n_3=1\),
and
\(r_1=r_2=r_3=1.\)
Consequently,
\[
(\det P)^{-2}
=\prod_{i=1}^{3}
(-1)^{(n_i-r_i)/2}n_i^{n_i}\\
=(-27)^2=729.
\]

The substitution $\sigma$ associated with
the change of basis satisfies
\(\sigma(y_h)=y\)
and
\(\sigma(y_{q_k})
=\frac{1}{3}
(z+\omega^{-k}t+\omega^{-2k}u)\),
for \(k=1,2\),
where, as before, we identify the variables
associated with the elements of
$M_2\setminus\{0\}$ with the elements
themselves.

Therefore,
\[
\begin{aligned}
\widetilde{\theta}_{M_2}
&=(\det P)^{-2}
\sigma(\widetilde{\theta}_{T,c})\\
&=729y^3\prod_{k=1}^{2}
\left(
\frac{z+\omega^{-k}t+\omega^{-2k}u}{3}
\right)^2\\
&=9y^3\prod_{k=1}^{2}
(z+\omega^{-k}t+\omega^{-2k}u)^2\\
&=9y^3(z^2+u^2+t^2-zu-zt-ut)^2.
\end{aligned}
\]

Finally, the substitution $\tau$ arising
from Steinberg's decomposition is given by
\(\tau(x_0)=x_0,\)
\(\tau(a)=a-x_0\)
for \(a\in M_2\setminus\{0\}),\)
where $x_0$ denotes the variable associated
with the zero element of $M_2$.

Consequently,
\[
\theta_{M_2}
=\tau(x_0\widetilde{\theta}_{M_2})\\
=9x_0(y-x_0)^3
(z^2+u^2+t^2-zu-zt-ut)^2.
\]


\section*{Acknowledgments}
The author acknowledges the use of ChatGPT (OpenAI) for assistance with English-language editing.


\bibliographystyle{plain}
\bibliography{ref-Det}

\end{document}